\documentclass[hidelinks,onefignum,onetabnum]{siamart251216}

\usepackage{amsfonts}
\usepackage{amssymb}
\usepackage{amsopn}
\usepackage{booktabs}
\usepackage{graphicx}
\usepackage{mathtools}
\usepackage{subcaption}
\usepackage{microtype}
\usepackage{cleveref}

\ifpdf
  \DeclareGraphicsExtensions{.pdf,.png,.jpg,.eps}
\else
  \DeclareGraphicsExtensions{.eps}
\fi

\DeclareMathOperator{\diag}{diag}

\definecolor{editcolor}{RGB}{0, 0, 0}

\usepackage[normalem]{ulem}
\newif\ifshowdeleted \showdeletedtrue

\usepackage{mathtools}
\newcommand{\Ainterior}{\mathcal{A}_{\text{in}}} %
\newcommand{\Aexterior}{\mathcal{A}_{\text{out}}} %
\newcommand{\Hinterior}{H_{\text{in}}}
\newcommand{\Ginterior}{G_{\text{in}}}
\newcommand{\Hexterior}{H_{\text{out}}}

\headers{Apodized Spectral Method for Hyperbolic PDEs}{C. N. Shen, D. Fortunato, K. J. Burns, W. M. van Rees}

\title{
Apodized spectral method with energy stability for hyperbolic PDEs on smooth irregular domains
\thanks{Submitted to the editors DATE.
\funding{C.N.S was funded by MIT CCSE College of Computing Graduate Fellowship. }}}

\author{Changxiao Nigel Shen\thanks{Center for Computational Science and Engineering, MIT, Cambridge, MA
  (\email{shen827@mit.edu}).}
  \and Daniel Fortunato\thanks{Center for Computational Mathematics \& Center for Computational Biology, Flatiron Institute, New York, NY
  (\email{dfortunato@flatironinstitute.org}).}
\and Keaton J. Burns\thanks{Department of Mathematics, MIT, Cambridge, MA
  (\email{kjburns@mit.edu}) \& Center for Computational Astrophysics, Flatiron Institute, New York NY.}
\and \mbox{Wim M. van Rees\thanks{Department of Mechanical Engineering, MIT, Cambridge, MA
  (\email{wvanrees@mit.edu}).}}}

\begin{document}

\maketitle

\begin{abstract}
This work develops an apodized spectral method for semi-linear hyperbolic partial differential equations with piecewise smooth coefficients posed on smooth irregular domains. The central idea is to smoothly truncate the regular interior representation before it reaches the boundary, and solve a coupled annular problem on a body-fitted grid that restores the missing boundary-layer dynamics. This ``apodization'' avoids ill-posed function extension across the physical boundary while maintaining spectral accuracy over the whole domain. The method specifically combines a Fourier pseudospectral discretization on a Cartesian Fourier region with a Fourier--Legendre discretization on a boundary-fitted annulus, and
the two representations are coupled by adjoint nonuniform-FFT-based transfer operators.
For linear model problems, the resulting semidiscrete operators are energy stable
and spectrally accurate. Numerical experiments for one- and two-dimensional
advection equations, variable- and discontinuous-coefficient wave equations, and
sine-Gordon equations demonstrate spectral convergence,
stable long-time behavior, and quasi-optimal $\mathcal{O}(N^d\log N)$ computational scaling in practical resolution regimes.
\end{abstract}



\section{Introduction}
\label{sec:introduction}

Spectral methods are a central tool for solving partial differential equations
with smooth solutions, because they achieve very high accuracy with
relatively few degrees of freedom. In simple geometries, fast algorithms such as
the fast Fourier transform (FFT) make the application of spectral differential
operators efficient~\cite{trefethen2000spectral, canuto2006spectral, boyd2001chebyshev}. This combination of accuracy and efficiency has motivated
high-quality spectral software in e.g.\ MATLAB (\texttt{Chebfun}~\cite{platte2010chebfun}),
Python (\texttt{Dedalus}~\cite{burns2020dedalus}), and Julia
(\texttt{ApproxFun.jl}~\cite{olver2014practical}). 

Domains with complex geometries remain a major obstacle preventing the application of spectral methods to general science and engineering problems. Standard global spectral bases are naturally adapted to periodic boxes, tensor-product intervals,
spheres, cylinders, and other simple domains. For complex geometries, one typically uses body-fitted meshes with finite element or spectral
element methods~\cite{patera1984spectral, korczak1986isoparametric}, which are flexible but incur potentially significant mesh generation overheads.

Several high-order approaches that avoid mesh generation on irregular domains are based on function
extension. Given a smooth function $f\in C^k(\Omega)$ on an irregular domain
$\Omega$, one can construct and discretize a globally smooth extension $\tilde f\in C^k(\mathcal{C})$ on a simple computational domain
$\mathcal{C}\supseteq\Omega$. Examples of this approach include generalized immersed boundary
methods based on polyharmonic extension~\cite{stein2016immersed,stein2017immersed},
Fourier continuation methods~\cite{bruno2010high, lyon2010high, bruno2014spatially, bruno2022two}, and related techniques for
elliptic problems~\cite{askham2017adaptive,fryklund2018partition}. These methods reach high but finite algebraic order, set by the smoothness of the extension in IBSE~\cite{stein2016immersed} and by the degree of the boundary polynomial fit in FC-Gram~\cite{amlani2016fc}. Such high-order function extension constructions, however, can introduce ill-conditioned numerical problems requiring careful treatment. Examples include high-precision precomputation in FC-Gram~\cite{fontana2020fourier} and the balance between conditioning and resolution in IBSE extension operators~\cite{stein2017immersed}. 
This is particularly important for time-dependent hyperbolic equations, where small
boundary artifacts may propagate and destabilize long-time computations; see,
for example, the time-dependent extension methods in
\cite{stein2019convergent,mac2021stable}. A related class of immersed finite difference methods replace stencil points across the boundary with extrapolated values from local polynomial interpolants to the solution. These methods have been shown to reach up to sixth order accuracy for elliptic and parabolic problems~\cite{gabbard2024high,gabbard2026high} and fifth order for the advection terms of hyperbolic problems~\cite{ji2026fourth}. These boundary corrections, however, require large stencils, and their stability is typically established by one-dimensional normal-mode analysis or numerically computed spectra rather than by proof~\cite{gabbard2023high,gabbard2026high}.

A different class of methods relies on overlapping (overset) grids, typically coupling different discretizations between a regular interior grid and a body-fitted annular grid near the boundary. Each grid evolves the full PDE on its own subdomain and receives data from the other grid at its artificial boundary, by interpolation or through interface conditions. This coupled problem is well posed at the continuous level~\cite{kopriva2022theoretical}, but its stable discretization is delicate. The coupling of different spectral discretizations can easily introduce spurious growing eigenmodes, and for discontinuous Galerkin spectral element approximations the energy is bounded only for a fixed polynomial order, mesh, and time unless artificial dissipation is added in the overlap~\cite{kopriva2025energy}. Provably stable couplings rely on carefully designed interface penalties or summation-by-parts operators~\cite{kopriva2022theoretical,glaubitz2026towards}, and such proofs are so far restricted to one space dimension~\cite{glaubitz2026towards}. Overlapping curvilinear patches are also used by Fourier continuation solvers in general domains, where the patches exchange solution values by local polynomial interpolation in the overlap regions and spectral filtering controls the growth of high-frequency errors~\cite{albin2011spectral,amlani2016fc}.

A subset of overset methods relies on complementary representations of the solution on interior and near-boundary grids. The interior solution, in contrast to function extension methods, is smoothly truncated before it reaches the physical boundary or interface. Truncation occurs through multiplication by a smooth mask, producing a function that can be extended by zero to a periodic box without creating a jump discontinuity. This technique is known in optics and signal processing as apodization~\cite{harris1978use,goodman2005introduction}. The remaining part of the solution is represented using a body-fitted annular grid. Within the field of spectral methods for partial differential equations, similar ideas first appeared in~\cite{platte2009hybrid}, where the authors use super-Gaussian window functions to couple a Fourier grid with Chebyshev--Gauss grids to solve hyperbolic problems on rectangular domains, featuring an empirically faster convergence rate than pure Chebyshev spectral methods. Further, this idea was recently described as ``function intension'' and combined with boundary integral methods to solve boundary value problems in 2D complex geometries \cite{stein2022spectrally,fortunato2025fully}. In these works, the authors use a spatially $C^\infty$ smooth Heaviside function to truncate and zero-extend the source term of a constant-coefficient elliptic PDE, which then allows a Fourier spectral method to accurately solve the equation in the interior of the domain. Three complementary problems are subsequently solved with a Chebyshev spectral method and boundary integral methods to obtain an accurate global solution to the problem. Similar ideas appear in the Arlequin finite element method, which partitions the energy of two overlapping models with weight functions that sum to one (but are not necessarily $C^\infty$), and glues the models in the overlap with a Lagrange multiplier that enforces their agreement~\cite{bendhia2005arlequin,albella2019mathematical}.

Our present work stems from the same apodization idea as the above works. We design an apodized spectral method for hyperbolic problems on smooth irregular domains. As in \cite{stein2022spectrally,fortunato2025fully}, the physical domain is represented by two overlapping regions: a Fourier region $F$ away from the boundary and a boundary annulus $\mathcal{A}$. In $F$, the solution is multiplied by a smooth Heaviside mask function $\Hinterior$ and zero-extended to a periodic box, where Fourier spectral differentiation is available. The dynamics removed by this apodization are carried by a second unknown on $\mathcal{A}$. The two representations are coupled through complementary Heaviside functions $\Hinterior$, $\Ginterior$ and $\Hexterior$, which satisfy a partition-of-unity property, as well as transfer operators chosen to be adjoint with respect to the relevant quadrature weights. This construction yields a split system that is consistent with the original PDE when the two representations agree in the overlap, and it leads to energy-stable semi-discretizations for the hyperbolic PDEs considered here. Our specific contribution lies in the joint design of the apodization and quadrature-adjoint transfer operators, evaluated using nonuniform FFTs (NUFFTs), to combine spectral spatial accuracy on smooth irregular domains with a discrete energy estimate for the linear and semilinear hyperbolic problems considered that holds uniformly in time and resolution, requiring neither filtering nor artificial dissipation.

The scope of the paper is hyperbolic PDEs, including linear
advection, linear wave propagation, and smooth semilinear sine-Gordon equations, in one and two dimensions.
The paper is organized as follows.
\Cref{sec:pedagogical-advection} motivates the construction through a
one-dimensional advection problem. \Cref{sec:general-formulation} gives the
general split formulation and continuous analysis. \Cref{sec:discretization}
describes the spatial discretization and transfer operators. \Cref{sec:wave-sg}
specializes the method to wave and sine-Gordon equations in two dimensions. \Cref{sec:results}
presents numerical experiments, and \cref{sec:discussion} concludes.

\section{A pedagogical one-dimensional advection problem}
\label{sec:pedagogical-advection}
We introduce the motivation for the apodized split formulation of hyperbolic PDEs in a
minimal setting. The model problem is deliberately simple: it could be treated
by standard finite difference or finite element methods, but it exposes the
specific obstruction faced by Fourier spectral methods on domains with irregular
boundaries. The formal consistency and stability analysis is deferred to
\cref{sec:general-formulation}.

\subsection{Zero extension}
\label{subsec:why-fourier-fails}

Consider the constant-coefficient advection equation
\begin{equation}
  u_t + a u_x = 0, \qquad x \in \Omega=\mathbb{T} \backslash \{4.0\},
  \label{eq:advection-1d}
\end{equation}
with smooth initial data, advection speed $a>0$, an inflow boundary condition at $4^+$, and outflow boundary condition at $4^-$. The domain is a periodic interval with one point removed, which may be
viewed as a degenerate boundary. If the solution is extended by zero across this
point and differentiated by a Fourier spectral method, the extended function is
not smooth on $\mathbb{T}$. The resulting Fourier derivative therefore suffers
from Gibbs oscillations and cannot converge spectrally~\cite{gottlieb1997gibbs}.

\subsection{Apodization as smooth truncation}
\label{subsec:smooth-truncation}

Apodization suppresses the solution smoothly
near the artificial boundary before applying the zero extension. Let $d(x)=\operatorname{dist}(x,\partial\Omega)$. We define an annular region around the domain boundary:
\[
  \mathcal{A}=\{x\in\Omega\mid d(x)\leq R\}.
\]

We may split the annulus into non-overlapping regions
\[
  \Aexterior=\{x\in\Omega\mid 0\leq d(x)\leq R/2\},
  \qquad
  \Ainterior=\{x\in\Omega\mid R/2\leq d(x)\leq R\}.
\]
The full annulus is therefore $\mathcal{A}=\Ainterior\cup
\Aexterior$. Additionally, we define the Fourier region as
$F=\Omega\setminus\Aexterior$: this is the spatial region where the Fourier grid points are active. Clearly, the overlap region between $F$ and $\mathcal{A}$ is $\Ainterior$. We define a set of spatial Heaviside masks that are $C^\infty$ smooth:
\begin{equation}
  H_{\mathrm{in}}(x) =
  \begin{cases}
    1, & x \in F \setminus \Ainterior = \Omega \setminus \mathcal{A} \\%
    \text{smooth transition to zero}, & x \in \Ainterior,\\
    0, & x \notin F%
  \end{cases}
  \label{eq:modified-masks-1d}
\end{equation}
and
\begin{equation}
  H_{\mathrm{out}}(x) =
  \begin{cases}
    1, & x \in F = \Omega\setminus\Aexterior, \\
    \text{smooth transition to zero}, & x \in \Aexterior,\\
    0, & x \notin \Omega
  \end{cases}
  \label{eq:mask-out-1d}
\end{equation}
with 
\[
G_{\mathrm{in}}(x) = 1-H_{\mathrm{in}}(x) \quad \text{in } \Omega.
\]

\begin{figure}[htbp]
\centering
\begin{subfigure}[t]{0.45\textwidth}
    \centering
    \includegraphics[width=\linewidth]{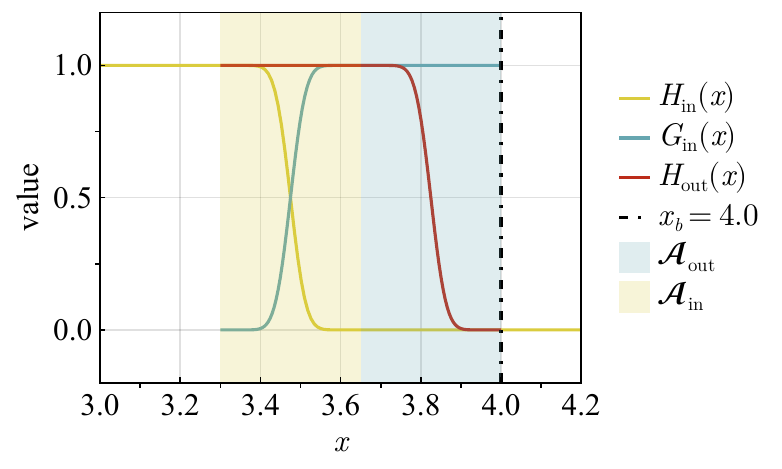}
    \caption{Heaviside functions}    
    \label{fig:masks}
\end{subfigure}\hfill
\begin{subfigure}[t]{0.54\textwidth}
    \centering
    \includegraphics[width=\linewidth]{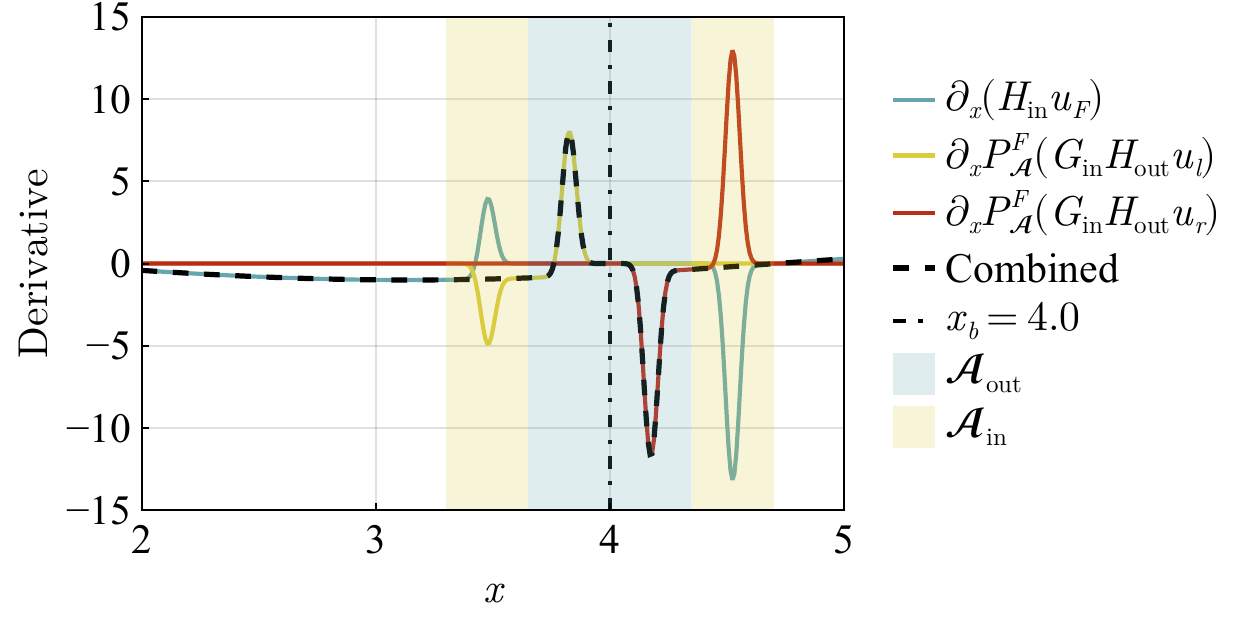}
    \caption{Combined derivatives}
    \label{fig:combine}
\end{subfigure}
    \caption{Left: smooth Heaviside functions $\Hinterior, \Ginterior$ and $\Hexterior$ on the left annulus of domain $\mathbb{T}\backslash\{4\}$. Right: diagonal and coupling contributions in the corrected split system~\eqref{eq:split-1d-corrected}. Their pointwise sum gives an accurate derivative in the Fourier region.}
\end{figure}

In \cref{fig:masks}, we plot all three masks on the left annulus of the 1D domain $\mathbb{T}\backslash \{4\}$, where the left annulus has a radius $R=0.7$.

Since $\Hinterior+\Ginterior=1$ on $\Omega$, the flux in \cref{eq:advection-1d} splits as $au=a\Hinterior u+a\Ginterior u$. The first part vanishes to all orders at the artificial boundary of $F$, so its zero extension is smooth on $\mathbb{T}$ and can be differentiated by the Fourier method. The second part is supported in $\mathcal{A}$, where the physical boundary condition is imposed. We therefore evolve $u_F\in L^2(F)$ with flux $a\Hinterior u_F$ and $u_{\mathcal{A}}\in L^2(\mathcal{A})$ with flux $a\Ginterior u_{\mathcal{A}}$, and add coupling terms that restore the missing part of each flux on the overlap $\Ainterior$:
\begin{equation}
    \begin{cases}
        \cfrac{\partial u_F}{\partial t}
        +a\left[\partial_x (H_{\mathrm{in}} u_F)
        +C_{F\mathcal{A}} u_\mathcal{A}\right]=0,
        & x \in F,\\
        \cfrac{\partial u_\mathcal{A}}{\partial t}
        +a\left[C_{\mathcal{A}F} u_F
        +\partial_x (G_{\mathrm{in}}u_\mathcal{A})\right]=0,
        & x \in \mathcal{A}.
    \end{cases}
\end{equation}

To derive the coupling terms, note that to restore the complete flux term in the equation for $u_F$, one needs a contribution of $a \Ginterior u_{\mathcal{A}}$ from the annulus. Transferring an annular field to the Fourier grid is spectrally accurate only if its zero extension to $\mathbb{T}$ is smooth, which fails for $\Ginterior u_{\mathcal{A}}$ because $\Ginterior=1$ at the physical boundary. We therefore use the coupling term $C_{F\mathcal{A}} u_{\mathcal{A}} =a\,\partial_x(\Hexterior\Ginterior u_{\mathcal{A}})$. This coupling term reduces to $a\,\partial_x(\Ginterior u_{\mathcal{A}})$ on $F$ since $\Hexterior(x)=1$ for $x \in F$, but since $H_{\mathrm{out}}G_{\mathrm{in}}f$ vanishes to all orders at both
boundaries of $\mathcal{A}$ for every smooth annular function $f$, its zero
extension converges spectrally on the Fourier grid. 

The reverse coupling must supply flux  $a \Hinterior u_F$ in the annular equation. We choose the operator $C_{\mathcal{A}F}$ so that the coupling conserves the weighted energy
\begin{equation}
  E(t)=\frac12\int_F \Hinterior u_F^2\,dx+\frac12\int_{\mathcal{A}} \Ginterior u_{\mathcal{A}}^2\,dx ,
  \label{eq:weighted-energy-1d}
\end{equation}
which equals $\frac12\|u\|_{L^2(\Omega)}^2$ when $u_F=u_{\mathcal{A}}=u$. Integrating the annulus-to-Fourier term by parts, with no boundary terms because $\Hinterior u_F$ and $\Hexterior\Ginterior u_{\mathcal{A}}$ vanish to all orders at the artificial boundaries, the coupling terms contribute
\begin{equation}
\left.\frac{dE}{dt}\right|_{\text{coupling}}
= a\int_{\mathcal{A}} \Ginterior u_{\mathcal{A}}
   \left[\Hexterior\partial_x(\Hinterior u_F)-C_{\mathcal{A}F}u_F\right]dx .
\end{equation}
This vanishes for all $u_F$ and $u_{\mathcal{A}}$ if $C_{\mathcal{A}F}u_F=\Hexterior\partial_x(\Hinterior u_F)$. This choice is also consistent with the PDE, since $\Hexterior=1$ on $\Ainterior$ and $\Hinterior=0$ on $\Aexterior$. Collecting these terms gives the apodized advection system corresponding to \cref{eq:advection-1d}:
\begin{equation}
    \begin{cases}
        \cfrac{\partial u_F}{\partial t}
        +a\left[\partial_x (H_{\mathrm{in}} u_F)
        +\partial_x (H_{\mathrm{out}}G_{\mathrm{in}} u_\mathcal{A})\right]=0,
        & x \in F,\\
        \cfrac{\partial u_\mathcal{A}}{\partial t}
        +a\left[H_{\mathrm{out}}\partial_x (H_{\mathrm{in}} u_F)
        +\partial_x (G_{\mathrm{in}}u_\mathcal{A})\right]=0,
        & x \in \mathcal{A}.
    \end{cases}
    \label{eq:split-1d-corrected}
\end{equation}
The two coupling operators are thus negative adjoints of each other in the inner product weighted by $\Hinterior$ and $\Ginterior$.

\Cref{fig:derivF} in the supplementary materials compares direct Fourier differentiation of a nonsmooth zero
extension with Fourier differentiation after apodization. The apodized field is
smooth on the periodic box and avoids the Gibbs oscillations seen in the direct
calculation. \Cref{fig:projection} in the supplementary materials shows the corresponding transfer limitation:
the Legendre-to-Fourier projection is accurate only after the annular function is multiplied by
$G_{\mathrm{in}}H_{\mathrm{out}}$. Once the diagonal and coupling terms are
computed spectrally, they combine to recover the derivative in the Fourier
region, as shown in \cref{fig:combine}.

\section{General apodized formulation and numerical analysis}
\label{sec:general-formulation}

This section presents the apodized split formulation for a scalar first-order
hyperbolic conservation law and records the continuous consistency and stability
properties of the discretization. Vector-valued systems require the same
masking and transfer principles, together with system-specific characteristic
boundary conditions, as discussed in \cref{sec:wave-sg} for the wave and sine-Gordon equations.

\subsection{Problem setup}
\label{subsec:domain-decomposition}

Let $\Omega\subset[0,2\pi]^d$ be a smooth domain with a smooth boundary
$\partial\Omega$. Consider
\begin{equation}
    \begin{cases}
        \cfrac{\partial u}{\partial t} + \nabla\cdot \mathbf{f}(u)= S(u,\mathbf{x},t),
        & \mathbf{x}\in \Omega,\\
        u(\mathbf{x}, t)=g(\mathbf{x},t),
        & \mathbf{x}\in\partial \Omega,\\
        u(\mathbf{x}, 0) = u_0(\mathbf{x}),
        & \mathbf{x}\in \Omega.
    \end{cases}
    \label{eq:original-scalar}
\end{equation}
For hyperbolic problems, $g$ denotes the incoming boundary data, and outgoing
characteristics are determined by the interior solution~\cite{gustafsson1995time,leveque2002finite}. Let $d(\mathbf{x})=\operatorname{dist}(\mathbf{x},\partial\Omega)$ and choose an
annulus width $R>0$ small enough that the normal coordinate map is nonsingular.
As before, we define
\[
  \mathcal{A}_{\mathrm{out}}=\{\mathbf{x}\in\Omega\mid 0\leq d(\mathbf{x})\leq R/2\},
  \qquad
  \mathcal{A}_{\mathrm{in}}=\{\mathbf{x}\in\Omega\mid R/2\leq d(\mathbf{x})\leq R\},
\]\[
  \mathcal{A}=\mathcal{A}_{\mathrm{in}}\cup\mathcal{A}_{\mathrm{out}},
  \qquad
  F=\Omega\setminus\mathcal{A}_{\mathrm{out}}.
\]
Thus $F$ and $\mathcal{A}$ overlap on $\mathcal{A}_{\mathrm{in}}$. The smooth masks $H_{\mathrm{in}}$, $G_{\mathrm{in}}$, and
$H_{\mathrm{out}}$ are the multidimensional analogues of
\cref{eq:modified-masks-1d,eq:mask-out-1d}. They satisfy
\begin{enumerate}
    \item $H_{\mathrm{in}}+G_{\mathrm{in}}=1$ on $\Omega$;
    \item $H_{\mathrm{in}}$ vanishes to all orders on the artificial boundary of
    $F$;
    \item $G_{\mathrm{in}}H_{\mathrm{out}}$ vanishes to all orders on the
    boundary of $\mathcal{A}$;
    \item $H_{\mathrm{out}}=1$ on $F$, and hence on the overlap
    $\mathcal{A}_{\mathrm{in}}$.
\end{enumerate}
The last two properties guarantee smoothness of the zero extensions used by the Fourier
grid. 

The masks are obtained by translating and dilating a one-dimensional smooth
Heaviside profile $h$. In this work, $h$ is constructed from numerically integrating the discrete prolate spheroidal sequences (DPSS)~\cite{slepian1978prolate,percival1993spectral}, with the bandwidth parameter $n_w$ controlling the transition profile. We choose the $n_w$ automatically based on the spatial resolution of the Fourier and annular grids to heuristically minimize the numerical error. A more detailed discussion of the functional form and bandwidth parameter is provided in \Cref{subsec:smooth-masks} of the supplementary materials. Alternatively, one may generate the Heaviside functions using the continuous prolate spheroidal wave functions (PSWF), which have optimal support in both physical and frequency spaces~\cite{slepian1961prolate}. Optimal bandwidth of a PSWF at a given Fourier resolution has been analytically found~\cite{liang2026accelerating}.

\subsection{Consistency of the split formulation}
\label{subsec:split-consistency}

Since $H_{\mathrm{in}}+G_{\mathrm{in}}=1$ on $\Omega$,
\cref{eq:original-scalar} can be written as
\begin{equation}
    \frac{\partial u}{\partial t}
    + \nabla \cdot \left(H_{\mathrm{in}}\mathbf{f}(u)
    +G_{\mathrm{in}}\mathbf{f}(u)\right)
    = S(u,\mathbf{x},t)
    \quad \text{in } \Omega .
    \label{eq:masked-original}
\end{equation}
Introduce $u_F$ on $F$ and $u_{\mathcal{A}}$ on $\mathcal{A}$. The apodized
split system is
\begin{equation}
    \begin{cases}
        \cfrac{\partial u_F}{\partial t}
        +\nabla \cdot \left(H_{\mathrm{in}} \mathbf{f}(u_F)\right)
        +\nabla \cdot \left(H_{\mathrm{out}} G_{\mathrm{in}}\mathbf{f}(u_\mathcal{A})\right)
        =S(u_F,\mathbf{x},t),
        & \mathbf{x}\in F,\\
        \cfrac{\partial u_\mathcal{A}}{\partial t}
        +H_{\mathrm{out}}\nabla \cdot \left(H_{\mathrm{in}} \mathbf{f}(u_F)\right)
        +\nabla \cdot \left(G_{\mathrm{in}}\mathbf{f}(u_\mathcal{A})\right)
        =S(u_\mathcal{A},\mathbf{x},t),
        & \mathbf{x}\in \mathcal{A}.
    \end{cases}
    \label{eq:split-general}
\end{equation}
The initial data are $u_F(\mathbf{x},0)=u_0(\mathbf{x})$ on $F$ and
$u_{\mathcal{A}}(\mathbf{x},0)=u_0(\mathbf{x})$ on $\mathcal{A}$.

\begin{theorem}
    Suppose $u$ is a solution to \ref{eq:original-scalar}. Then 
    \begin{align}
        u_F(\mathbf{x}, t)=u(\mathbf{x}, t)\text{ for all } \mathbf{x} \in F, \;t\geq 0, \\
        u_{\mathcal{A}}(\mathbf{x}, t)=u(\mathbf{x}, t)\text{ for all } \mathbf{x} \in \mathcal{A},\;t\geq 0,
    \end{align} is a solution to the coupled system \ref{eq:split-general}.
\end{theorem}

\begin{proof}
    A direct substitution suffices. 
If $u_F=u_{\mathcal{A}}=u$ in the overlap and $u$ solves
\cref{eq:original-scalar}, then \cref{eq:split-general} reduces to the original
PDE on both subdomains. On $F\setminus\mathcal{A}$, $H_{\mathrm{in}}=1$ and
$G_{\mathrm{in}}=0$. On $\Ainterior$,
$H_{\mathrm{out}}=1$ and $H_{\mathrm{in}}+G_{\mathrm{in}}=1$. The same identities
give the reduction on $\mathcal{A}$, with physical boundary data supplied only
on $\partial\Omega$.
\end{proof}

\subsection{Boundary conditions}
\label{subsec:boundary-conditions}

No physical data are imposed at artificial boundaries. In the Fourier equation,
the flux $H_{\mathrm{in}}\mathbf{f}(u_F)$ vanishes to all orders at the
artificial boundary of $F$. Consequently, no incoming characteristic data enter
through that boundary. In the annular equation, the flux
$G_{\mathrm{in}}\mathbf{f}(u_{\mathcal{A}})$ vanishes to all orders at the artificial boundary of $\mathcal{A}$. The only possible inflow boundary
for the annular problem is therefore the physical boundary $\partial\Omega$,
where the incoming data $g$ from \cref{eq:original-scalar} are imposed.

\subsection{Continuous stability and consistency}
\label{subsec:continuous-stability}

The continuous stability mechanism is most transparent for the one-dimensional
linear advection problem with $\mathbf{f}(u)=u$ and homogeneous source term. In
this case,
\begin{equation}
    \frac{\partial U}{\partial t} = \mathcal{L}U,
    \qquad U=[u_F;\,u_{\mathcal{A}}],
\end{equation}
where, formally,
\begin{equation}
    \mathcal{L} = -\begin{bmatrix}
        D_F H_{\mathrm{in}} &
        D_F P_F^{\mathcal{A}}H_{\mathrm{out}} G_{\mathrm{in}}\\
        H_{\mathrm{out}} P_\mathcal{A}^F D_F H_{\mathrm{in}} &
        D_\mathcal{A}G_{\mathrm{in}}
    \end{bmatrix}.
\end{equation}
Here $D_F$ and $D_\mathcal{A}$ denote the continuous differentiation operators
on $F$ and $\mathcal{A}$, and $P_F^\mathcal{A}$ and $P_\mathcal{A}^F$ denote
the formal restriction/extension maps between the two representations. They are
chosen as adjoints in the sense that
\begin{equation}
    \left\langle u, P_F^\mathcal{A} v\right\rangle_F
    =
    \left\langle P_\mathcal{A}^Fu, v\right\rangle_{\mathcal{A}}.
\end{equation}

With this adjoint pairing, the operator is formally nonexpansive in the weighted
inner product
\begin{equation}
\left\langle [u_F;u_{\mathcal{A}}],[v_F;v_{\mathcal{A}}]\right\rangle_W
=
\left\langle H_{\mathrm{in}}u_F, v_F\right\rangle_F
+
\left\langle G_{\mathrm{in}}u_{\mathcal{A}}, v_{\mathcal{A}}\right\rangle_{\mathcal{A}}.
\end{equation}
The estimate follows from integration by parts, the vanishing of the masked
fluxes at artificial boundaries, and the adjointness of the coupling terms. This
energy estimate supports uniqueness under the standard well-posedness
assumptions for the underlying hyperbolic problem and under the assumption that
the weighted inner product is positive definite on the represented physical
state~\cite{tadmor2003entropy}. In addition, when $u_F=u_{\mathcal{A}}=u$, the weighted norm is equivalent to the physical $L^2$ norm of $u$:
\begin{align*}
    \|[u_F;u_\mathcal{A}]\|_W^2
    &= \left\langle H_{\mathrm{in}}u, u\right\rangle_\Omega
     + \left\langle G_{\mathrm{in}}u, u\right\rangle_\Omega\\
    &= \left\langle (H_{\mathrm{in}}+G_{\mathrm{in}})u, u\right\rangle_\Omega
     = \|u\|_{L^2(\Omega)}^2.
\end{align*}
The energy stability naturally extends to semi-linear hyperbolic PDEs in higher dimensions with minimal modification. For nonlinear hyperbolic conservation laws, an entropy stability analysis will be needed, which we leave as future work.
\subsection{Conservation of mismatch}
\label{subsec:mismatch}

The overlap mismatch $m(\mathbf{x}, t) \in L^2(\Ainterior \times [0, \infty))$ is defined as the difference $m = u_F-u_{\mathcal{A}}$ on
$\Ainterior$. For the homogeneous split system without source terms, we have the following theorem:
\begin{theorem}
    The overlap mismatch satisfies \begin{equation}
        \frac{\partial}{\partial t}m(\mathbf{x}, t) = 0 \text{ on }F\cap \Ainterior.
    \end{equation}
\end{theorem}

\begin{proof}
Subtracting the two
equations in \cref{eq:split-general} on the overlap region gives
\begin{equation}
    \frac{\partial}{\partial t}(u_F-u_{\mathcal{A}})
    +(1-H_{\mathrm{out}})\nabla\cdot\left(H_{\mathrm{in}}\mathbf{f}(u_F)\right)
    +\nabla\cdot\left((H_{\mathrm{out}}-1)G_{\mathrm{in}}\mathbf{f}(u_{\mathcal{A}})\right).
\end{equation}
Since $H_{\mathrm{out}}=1$ on $\Ainterior$, the coupling does not amplify
the mismatch in the continuous problem. This gives
\begin{equation}
    \frac{\partial m}{\partial t} = \frac{\partial}{\partial t}(u_F-u_{\mathcal{A}})=0.
    \label{eq:mismatch} 
\end{equation}
\end{proof}
Thus a spatial discretization error of size $\mathcal{O}(\varepsilon)$ in the initial
overlap matching is expected to remain bounded at the same order up to time discretization error.

\subsection{Solution reconstruction}
Suppose that \ref{eq:split-general} can be solved accurately to obtain $u_F$ and $u_{\mathcal{A}}$. The next question is, can we reconstruct the solution $u$ to Equation \ref{eq:original-scalar} with high precision? The next theorem answers this question to some extent. 

\begin{theorem}
\label{thm:reconstruction}
    Define the reconstructed solution as \begin{equation}
        u_c = \begin{cases}
            u_F & \text{in }F\backslash \mathcal{A}, \\
            \Hinterior  u_F + \Ginterior u_{\mathcal{A}} & \text{in }\Ainterior,\\
            u_{\mathcal{A}} & \text{in }\Aexterior.
        \end{cases}
    \end{equation}
    Suppose $u_F, u_{\mathcal{A}}$ satisfy equation \ref{eq:split-general} with initial conditions \begin{align}
        u_F(\mathbf{x}, 0) &= u_{F,0}(\mathbf{x}) \text{ in } F, \\
        u_{\mathcal{A}}(\mathbf{x}, 0) &= u_{\mathcal{A},0}(\mathbf{x}) \text{ in } \mathcal{A},
    \end{align} and boundary condition $u_{\mathcal{A}}=g$ on $\partial \Omega$. If $u_{\mathcal{A},0}(\mathbf{x})=u_0(\mathbf{x})$ in $\mathcal{A}$, and $u_{F,0}(\mathbf{x})=u_0(\mathbf{x})$ in $F$, then $u_c$ solves Equations~\ref{eq:original-scalar}.
\end{theorem}
\begin{proof}
1. In $F\backslash \mathcal{A}$, $u_c=u_F$, so that \begin{equation}
    \frac{\partial u_c}{\partial t} = \frac{\partial u_F}{\partial t} = - \nabla \cdot \Hinterior \mathbf{f}(u_F) - \nabla \cdot \Hexterior \Ginterior \mathbf{f}(u_{\mathcal{A}}). 
\end{equation}
Since $\Hinterior =1$ and $\Ginterior =0$ in $F\backslash \mathcal{A}$, this reduces to 
\begin{equation}
    \frac{\partial u_c}{\partial t} = -\nabla \cdot \mathbf{f}(u_F) = -\nabla \cdot \mathbf{f}(u_c).
\end{equation}

2. In $\Aexterior$, $u_c=u_{\mathcal{A}}$, so 
\begin{equation}
    \frac{\partial u_c}{\partial t} = \frac{\partial u_{\mathcal{A}}}{\partial t} = -\left(\Hexterior \nabla \cdot \Hinterior \mathbf{f}(u_F) +\nabla \cdot \Ginterior \mathbf{f}(u_{\mathcal{A}})\right).
\end{equation} 
Here, we use the fact that $\Ginterior =1$ and $\Hinterior =0$ in $\mathcal{A}_{out}$, and deduce 
\begin{equation}
    \frac{\partial u_c}{\partial t} = -\nabla \cdot \mathbf{f}(u_{\mathcal{A}}) = -\nabla \cdot \mathbf{f}(u_c).
\end{equation}

3. In $\Ainterior$, $u_c=\Hinterior u_F +\Ginterior u_{\mathcal{A}}$, so \begin{align}
    \frac{\partial u_c}{\partial t} =& - \Hinterior \left[\nabla \cdot \Hinterior \mathbf{f}(u_F) +\nabla \cdot \Hexterior \Ginterior \mathbf{f}(u_{\mathcal{A}})\right] \\
    & - \Ginterior \left[\Hexterior \nabla \cdot \Hinterior \mathbf{f}(u_F) +\nabla \cdot \Ginterior \mathbf{f}(u_{\mathcal{A}})\right].
\end{align}
Observe that $\Hexterior =1$ here, so 
\begin{align}
    \frac{\partial u_c}{\partial t} =& -\left(\nabla \cdot \Hinterior \mathbf{f}(u_F) + \nabla \cdot \Ginterior \mathbf{f}(u_{\mathcal{A}})\right)\\
    \neq &- \nabla \cdot \mathbf{f}(\Hinterior u_F + \Ginterior u_{\mathcal{A}}) = -\nabla \cdot \mathbf{f}(u_c).
\end{align}
For a general problem where $\mathbf{f}(u)$ is nonlinear, we need to assume the initial condition of $u_F$ and $u_{\mathcal{A}}$ match on $\Ainterior$. In this case, by the conservation of mismatch (\cref{subsec:mismatch}), we state that $u_F=u_{\mathcal{A}}$ on $\Ainterior$ for all $t\geq 0$, and hence \begin{equation}
    u_F = u_{\mathcal{A}} = \Hinterior  u_F + \Ginterior u_{\mathcal{A}}=u_c.
\end{equation} Consequently, 
\begin{equation}
    \nabla \cdot (\Hinterior \mathbf{f}(u_F)) + \nabla \cdot (\Ginterior \mathbf{f}(u_{\mathcal{A}}))=\nabla \cdot [(\Hinterior +\Ginterior )\mathbf{f}(u_c)] = \nabla \cdot \mathbf{f}(u_c).
\end{equation}
This suggests that under these conditions, $u_c$ solves Equation \ref{eq:original-scalar} with the appropriate initial and boundary conditions.
\end{proof}
\section{Spatial discretization}
\label{sec:discretization}

This section describes the spatial discretization of the diagonal and coupling
terms in \cref{eq:split-general}. The Fourier region is discretized by a
Cartesian Fourier grid after smooth zero extension. The annular region is
discretized by a boundary-fitted Fourier--Legendre grid. The two grids are
coupled by adjoint NUFFT-based transfer operators.

Assume that the boundary $\partial\Omega=\Gamma$ is parameterized by a smooth
closed curve
\begin{equation}
    \mathbf{X}(s)=\left(X(s),Y(s)\right), \qquad s\in\mathbb{T},
\end{equation}
with constant speed
\begin{equation}
    \phi(s)=\sqrt{X_s(s)^2+Y_s(s)^2}=\phi_0,
\end{equation}
where subscript $s$ denotes differentiation with respect to the boundary parameter $s$. A variable-speed parametrization can first be reparameterized spectrally to
constant speed. The unit normal and signed curvature are then
\begin{equation}
    \mathbf{n}(s)=\frac{Y_s(s)\hat{\mathbf{x}}-X_s(s)\hat{\mathbf{y}}}{\phi_0},
    \qquad
    \kappa(s)=-\mathbf{n}(s)\cdot\mathbf{X}_{ss}(s)/\phi_0^3,
\end{equation} where $\hat{\mathbf{x}}$ and $\hat{\mathbf{y}}$ are unit vectors in the $x$ and $y$ directions, respectively.
The annulus is represented by the normal-coordinate map
\begin{equation}
    \mathbf{x}(r,s)=\mathbf{X}(s)+r\mathbf{n}(s), \qquad r\in[0,R],
\end{equation}
where $R<1/\max_s|\kappa(s)|$ is chosen so that the map is nonsingular. 

The tangential coordinate is discretized by equispaced Fourier points, and the
normal coordinate is discretized by Gauss--Legendre--Lobatto (GLL) points (alternatively, one can use Gauss--Legendre, which do not include endpoints). To avoid severe aliasing in the annular-to-Fourier transfer, we follow the standard Nyquist sampling theorem to restrict the largest physical grid spacing in the annulus to be no larger than the background Cartesian grid spacing $h$.
The Fourier grid is obtained by retaining the Cartesian grid points in
$[0,2\pi]^d$ that lie in $F$.

\subsection{Fourier discretization on the Fourier region}
\label{subsec:fourier-Fourier}

Consider the diagonal Fourier-region term
$\nabla\cdot(H_{\mathrm{in}}\mathbf{f}(u_F))$ in
\cref{eq:split-general}. Since $H_{\mathrm{in}}$ and all of its derivatives
vanish at the artificial boundary of $F$, the masked flux can be extended by
zero to the full periodic box without loss of smoothness. Let $E$ denote this
zero-extension operator:
\begin{equation}
    E\mathbf{v}(\mathbf{x}) =
    \begin{cases}
        \mathbf{v}(\mathbf{x}), & \mathbf{x}\in F,\\
        0, & \mathbf{x}\notin F .
    \end{cases}
\end{equation}
If $\mathbf{f}(u_F)$ is smooth in $F$, then
$E(H_{\mathrm{in}}\mathbf{f}(u_F))$ is smooth on the periodic box.

In one spatial dimension, the Fourier discretization of the derivative is
\begin{equation}
    \partial_x \mathbf{v}_F
    \approx
    E^\top \mathcal{F}^{-1}(\mathrm{i}k)\mathcal{F}E \mathbf{v}_F,
    \qquad
    \mathbf{v}_F=H_{\mathrm{in}}\mathbf{f}(u_F),
\end{equation}
where $\mathcal{F}$ and $\mathcal{F}^{-1}$ denote the FFT and inverse FFT, and $E^\top$ is the extraction operator that outputs the field values on $F$ only. In
higher-dimensional advection problems, variable-coefficient advection should be
written in a skew-symmetric form when energy stability is required~\cite{chan2019skew}. For a divergence-free
velocity field $\mathbf{a}$ and scalar state $u$, the corresponding continuous
operator is
\begin{equation}
    \mathcal{D}_{\mathbf{a}}u
    =
    \frac{1}{2}\left(\nabla\cdot(\mathbf{a}u)+\mathbf{a}\cdot\nabla u\right).
    \label{eq:skew-advection}
\end{equation}

\subsection{Energy-stable discretization of the annulus problem}
\label{subsec:annulus-discretization}
The annular terms are discretized by a nodal Legendre--Galerkin spectral method with a single element per annulus, using GLL nodes in the radial direction and equispaced Fourier nodes in the tangential direction~\cite{kopriva2009implementing,hesthaven2008nodal}. Divergence and gradient operators are written in the mapped coordinates $(\xi,\eta)$ in terms of contravariant fluxes, and the physical boundary condition is imposed weakly through the numerical flux~\cite{kopriva2009implementing,kopriva2014energy}. With the diagonal quadrature weight (or mass) matrix $W$ containing the GLL weights and the Jacobian, the weak-form differentiation matrix $D_h$ satisfies the discrete integration-by-parts identity
\begin{equation}
    u_h^\top W D_h u_h + u_h^\top D_h^\top W u_h = \hat{u}^2\big|_{x_l}^{x_r},
    \qquad u_h\in P_{M-1},
    \label{eq:annulus-sbp}
\end{equation}
in one dimension, and the analogous summation-by-parts property holds in mapped coordinates~\cite{hesthaven2008nodal,kopriva2014energy}. Together with an upwind numerical flux $\hat u$, equation~\ref{eq:annulus-sbp} gives the energy stability of the annular diagonal block. The identity does not hold with the same diagonal-mass structure on a Chebyshev grid, because Clenshaw--Curtis quadrature with $M$ points is exact only up to degree $M-1$~\cite{trefethen2008gauss}, whereas GLL quadrature integrates $u_h^2$ (degree $2M-2$) exactly. For this reason, Legendre rather than Chebyshev nodes are used on the annulus.

\subsection{Adjoint transfer operators}
\label{subsec:adjoint-transfer}

Energy stability of the full semidiscrete system depends on the coupling blocks
being adjoint under the quadrature-weighted inner product, and that the diagonal terms are themselves energy stable. The transfer from the
Cartesian Fourier grid to the annular grid is defined by
\begin{equation}
    P_\mathcal{A}^F u := (\mathcal{N\! F}_2)\mathcal{F}Eu,
\end{equation}
where $\mathcal{N\! F}_2$ denotes the type-II NUFFT from Fourier coefficients to
nonuniform GLL points in physical space. The reverse transfer is
defined by weighted adjointness:
\begin{equation}
    W_F P_F^\mathcal{A} = (W_\mathcal{A}P_\mathcal{A}^F)^\top .
\end{equation}
Here $W_F$ contains the trapezoidal quadrature weights on the Cartesian grid,
and $W_\mathcal{A}$ contains the GLL quadrature weights on the
annular grid.

The Fourier-to-Legendre projection $P_\mathcal{A}^F$ is spectrally accurate for any function
$f\in C^\infty(F)$ whose zero extension, $Ef(\mathbf{x})$, 
is smooth on the periodic box. Similarly, $P_F^\mathcal{A}$ is spectrally
accurate for annular functions whose zero extension is smooth on the periodic
box. This is precisely why the annular-to-Fourier coupling uses the masked
quantity $G_{\mathrm{in}}H_{\mathrm{out}}f$, as discussed in section~\ref{sec:pedagogical-advection}

With these transfer operators, the term
$H_{\mathrm{out}}P_\mathcal{A}^FD_FH_{\mathrm{in}}$ is discretized in one
dimension as
\begin{align}
    H_{\mathrm{out}} P_\mathcal{A}^F D_F H_{\mathrm{in}}
    &\approx
    H_{\mathrm{out}}(\mathcal{N\! F}_2)\mathcal{F}E E^\top
    \mathcal{F}^{-1}(\mathrm{i}k)\mathcal{F}EH_{\mathrm{in}} \\
    &=
    H_{\mathrm{out}}(\mathcal{N\! F}_2)(\mathrm{i}k)\mathcal{F}EH_{\mathrm{in}}.
\end{align}
The adjoint coupling term is
\begin{align}
    D_FP_F^{\mathcal{A}}H_{\mathrm{out}} G_{\mathrm{in}}
    &\approx
    E^\top \mathcal{F}^{-1}(\mathrm{i}k)\mathcal{F}E W_F^{-1}
    E^\top\mathcal{F}^\dagger(\mathcal{N\! F}_2)^\dagger
    W_\mathcal{A}H_{\mathrm{out}}G_{\mathrm{in}}\\
    &=
    \frac{1}{h}E^\top\mathcal{F}^{-1}(\mathrm{i}k)(\mathcal{N\! F}_1)
    W_\mathcal{A}H_{\mathrm{out}}G_{\mathrm{in}},
    \label{eq:cross2}
\end{align}
where $W_F=hI$, $\mathcal{F}^\dagger=\mathcal{F}^{-1}$, and
$(\mathcal{N\! F}_2)^\dagger=\mathcal{N\! F}_1$, the type-I NUFFT.

\subsection{Semidiscrete operator and stability}
\label{subsec:semidiscrete-stability}

\begin{figure}[htbp]
\centering
\includegraphics[width=0.95\linewidth]{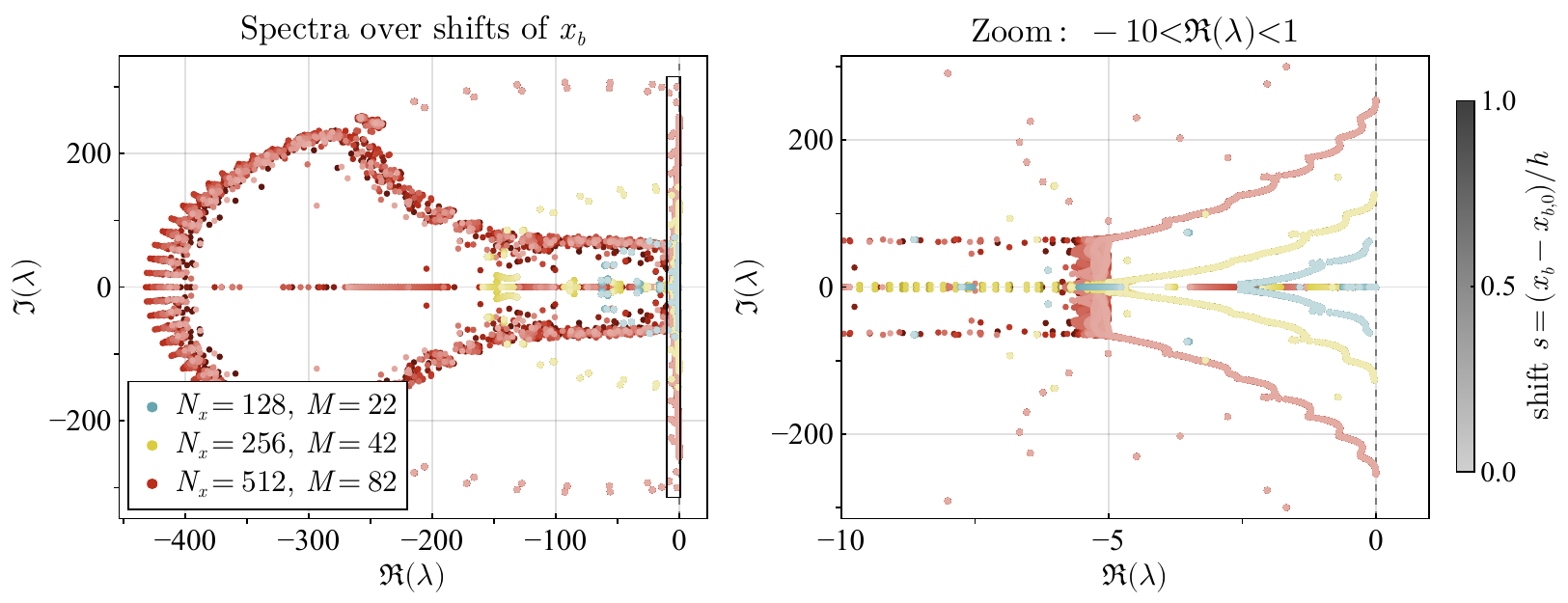}
\caption{Eigenvalue spectra of the apodized advection operator at different resolution for different locations of boundary point $x_b$. Note that energy stability guarantees that all the eigenvalues lie on the left half complex plane. \label{fig:errorstability}}
\end{figure}

For the one-dimensional advection example, the semidiscrete operator can be
written as
\begin{align}
    \mathcal{L}_h
    &= -\begin{bmatrix}
        E^\top \mathcal{F}^{-1}(\mathrm{i}k)\mathcal{F}E &
        \frac{1}{h}E^\top \mathcal{F}^{-1}(\mathrm{i}k)(\mathcal{N\! F}_1)
        W_\mathcal{A}H_{\mathrm{out}}\\
        H_{\mathrm{out}}(\mathcal{N\! F}_2)(\mathrm{i}k)\mathcal{F}E &
        D_h
    \end{bmatrix}
    \begin{bmatrix}
        H_{\mathrm{in}} & 0 \\ 0 & G_{\mathrm{in}}
    \end{bmatrix}
    = \mathcal{L}_1\mathcal{L}_2 .
\end{align}
Let $W=\diag(W_F,W_\mathcal{A})$. The adjoint transfer construction and the
annular SBP identity imply
\begin{equation}
    W\mathcal{L}_1+\mathcal{L}_1^\top W
    =
    \begin{bmatrix}
        0 & 0\\
        0 & \preceq 0
    \end{bmatrix}
    \preceq 0 .
\end{equation}
Since $\mathcal{L}_2$ is diagonal and positive semidefinite, the resulting
semidiscrete operator is energy stable in the corresponding weighted seminorm.
\Cref{fig:errorstability} verifies this behavior numerically by showing that
the eigenvalues of the advection operator in the pedagogical problem (Section~\ref{sec:pedagogical-advection}) lie in the closed left half-plane. At every resolution level, the exact boundary location $x_b$ shifts within one grid width $h$, which produces a spectra series. All the spectra in this test exhibit no spurious eigenvalues, consistent with our theoretical energy stability analysis.

This energy estimate controls only a
weighted seminorm of the semidiscrete state, since $\Hinterior$ and
$\Ginterior$ become arbitrarily small near the artificial boundaries of $F$ and
$\mathcal{A}$, respectively. The quantity of interest, however, is the
reconstructed solution $u_c$ of \cref{thm:reconstruction}, which can be written
as $u_c=\Hinterior u_F+\Ginterior u_{\mathcal{A}}$ on all of $\Omega$. At the
continuous level, $\Hinterior+\Ginterior=1$ implies that the weighted energy
\cref{eq:weighted-energy-1d} satisfies
$2E(t)=\|u_c\|_{L^2(\Omega)}^2+\int_{\Ainterior}\Hinterior\Ginterior(u_F-u_{\mathcal{A}})^2\,\mathrm{d}\mathbf{x}$,
so it controls $u_c$ in the full $L^2$ norm. The same result holds for the semi-discretized system too. A detailed analysis is given in \cref{sec:sm-stability-proofs} of the supplementary materials.

\section{Specialization to wave and sine-Gordon equations}
\label{sec:wave-sg}

The simplest non-trivial linear hyperbolic equation beyond advection is perhaps the wave equation, \begin{equation}
    u_{tt} = c^2 \Delta u.
\end{equation} 
A direct nonlinear (semilinear) extension is the sine-Gordon equation~\cite{ablowitz1974inverse, cuevas2014sine, dauxois2006physics}, \begin{equation}
    u_{tt} = c^2 \Delta u - \sin u.
\end{equation}
In this section, we outline the key steps of using apodization to solve the wave equation and the sine-Gordon equation on smooth irregular domains.

\subsection{Linear wave equation}
\label{subsec:linear-wave}
Let $\phi = u_t$, $\mathbf{v}=\nabla u$, then the wave equation can be equivalently written as \begin{equation}
    \begin{cases}
        \partial_t \phi = c^2 \nabla \cdot \mathbf{v}\\
        \partial_t \mathbf{v} = \nabla \phi
    \end{cases}.
\end{equation} The energy of this system of PDEs is defined as \begin{equation}
    \mathcal{E}(t) = \frac{1}{2}\int_\Omega \phi^2/c^2 + |\mathbf{v}|^2 \mathrm{d}\Omega.
\end{equation} Taking time derivative, plugging in the wave equation, and applying the divergence theorem, we obtain \begin{align}
    \begin{split}
        \frac{\mathrm{d}\mathcal{E}}{\mathrm{d}t} =\int_{\partial \Omega}\phi \mathbf{v}\cdot \mathbf{n}\ \mathrm{d}s.
    \end{split}
\end{align}
Define Riemann invariants $w^+=\phi+c v_n$ and $w^-=\phi-c v_n$ where $v_n=\mathbf{v}\cdot \mathbf{n}$ is the normal flux on the boundary. Then $\phi=0.5(w^++w^-)$ and $cv_n = 0.5(w^+-w^-)$. Hence, the change of energy is the term \begin{equation}
    c^2\phi v_n=c\frac{w^++w^-}{2}\frac{w^+-w^-}{2} = \frac{c}{4}[(w^+)^2-(w^-)^2].
\end{equation} In order to obtain a stable discretization to the wave equation, we need to impose $w^-$ (incoming flux) as a boundary condition, but not $w^+$ (outgoing flux)~\cite{gustafsson1995time}. For homogeneous Dirichlet boundary conditions, we set $w^-_{\text{bc}} = -w^+_{\text{int}}$. For homogeneous Neumann boundary conditions, instead, we use $w^-_{\text{bc}} = w^+_{\text{int}}$.
After finding the boundary condition for the Riemann invariants, we can reconstruct the boundary state as \begin{align}
    \phi_{\text{bc}} &= \frac{1}{2}(w^+_{\text{int}}+w^-_{\text{bc}}),\\
    v_{n,\text{bc}} &= \frac{1}{2c}(w^+_{\text{int}}-w^-_{\text{bc}}).
\end{align}

Now we apply the apodization technique to the wave equation and obtain an equivalent system of equations: \begin{equation}
    \begin{cases}
            \partial_t \phi_F =c^2\left(\nabla \cdot \Hinterior  \mathbf{v}_F +\nabla \cdot \Hexterior  \Ginterior  \mathbf{v}_\mathcal{A}\right) & \text{in }F\\
            
            \partial_t \mathbf{v}_F = \nabla \Hinterior  \phi_F + \nabla \Hexterior \Ginterior  \phi_\mathcal{A} & \text{in }F
        \\
            \partial_t \phi_\mathcal{A} =c^2\left(\Hexterior \nabla \cdot \Hinterior  \mathbf{v}_F +\nabla \cdot \Ginterior  \mathbf{v}_\mathcal{A}\right) & \text{in }\mathcal{A}\\
            
            \partial_t \mathbf{v}_\mathcal{A} = \Hexterior \nabla \Hinterior  \phi_F + \nabla \Ginterior  \phi_\mathcal{A} & \text{in }\mathcal{A}
    \end{cases}
\end{equation}
Using Fourier--Legendre spectral methods, the discrete system of equations is
\begin{equation}
    \partial_t \Phi_h = \mathcal{L} \Phi_h
\end{equation}
where $\Phi_h = [\phi_F, \mathbf{v}_F, \phi_\mathcal{A}, \mathbf{v}_\mathcal{A}]^\top$, and 
\begin{equation}
    \mathcal{L} = \begin{bmatrix}
        0 & \mathrm{div}_F \Hinterior  & 0 &\mathrm{div}_F P_F^\mathcal{A} \Hexterior  \Ginterior \\
        \mathrm{grad}_F \Hinterior  & 0 & \mathrm{grad}_F P_F^\mathcal{A} \Hexterior  \Ginterior  & 0 \\
        0 & \Hexterior  P^F_\mathcal{A}\mathrm{div}_F \Hinterior  & 0 & \mathrm{div}_\mathcal{A}\Ginterior \\
        \Hexterior P^F_\mathcal{A} \mathrm{grad}_F \Hinterior  & 0 & \mathrm{grad}_\mathcal{A}\Ginterior  & 0
    \end{bmatrix}.
    \label{eq:wave-operator}
\end{equation}
One can check that $\mathcal{L}$ is energy stable with respect to the intrinsic mass matrix $W$ associated with this discretization, as long as the annulus discretization is itself energy stable.

\subsection{Sine-Gordon equation}
\label{subsec:sine-gordon}

For the sine-Gordon equation
\begin{equation}
  u_{tt}-c^2\Delta u + \sin u = 0,
  \label{eq:sine-gordon}
\end{equation}
we use the same first-order variables and treat the nonlinearity as a local source,
\begin{equation}
  \partial_t\phi=c^2\nabla\cdot\mathbf{v}-\sin u,\qquad
  \partial_t\mathbf{v}=\nabla\phi,\qquad
  \partial_t u=\phi.
  \label{eq:sine-gordon-first-order}
\end{equation}
The energy of the sine-Gordon system~\cite{sasaki1981geometric, dauxois2006physics} is
\begin{equation}
  E(t) = \int_\Omega \frac{1}{2}\left(\frac{\phi^2}{c^2}+|\mathbf{v}|^2\right) + (1-\cos u)/c^2\, \mathrm{d}\Omega.
\end{equation}
It is straightforward to modify the apodization approach to handle the nonlinear term, since it is a local source that does not involve derivatives. The dynamics of $\phi$ and $\mathbf{v}$ are still governed by the same diagonal and coupling operators as in the linear wave equation, and the nonlinearity only enters as an additional source term in the $\phi$ equation. Hence, \begin{equation}
  \partial_t \Phi_h = \mathcal{L} \Phi_h + S(u_h),
\end{equation} where $\mathcal{L}$ is defined in Equation~\ref{eq:wave-operator}, and $S = [-\sin (u_F), 0, -\sin (u_\mathcal{A}), 0]^\top$. The evolution of $u$ can be reconstructed from $\phi$ and $\mathbf{v}$ by additionally integrating $\partial_t u = \phi$ pointwise in the space. A detailed stability analysis of this semilinear system is presented in \cref{cor:sine-gordon-stability} of the supplementary materials.

\section{Time integration}
\label{subsec:time-integration}

Throughout this paper, we use a fourth-order explicit Runge--Kutta (RK) method for time integration~\cite{carnahan1969applied}. Since the semidiscrete operator is energy stable, the resulting fully discrete method is also stable under a suitable Courant--Friedrichs--Lewy (CFL) condition. For linear problems, the CFL condition can be computed from the eigenvalue spectrum of the semidiscrete operator. Alternatively, it can be estimated from the maximum wave speed and the minimum grid spacing in the Fourier and annular regions. A well-known fact is that the GLL grid has a grid clustering near the two ends which scales as $\mathcal{O}(h^2)$. One might therefore be concerned that the CFL constraint of our method scales as $\Delta t \sim \mathcal{O}(h^2)$. However, in our numerical experiment (\cref{fig:adv_cfl}) the threshold is only slightly worse than $\mathcal{O}(h)$. This behavior is pre-asymptotic: the spectral radius of the annular operator grows as $\mathcal{O}(M^2)$, so the restriction must eventually approach $\mathcal{O}(h^2)$ as $M$ increases. In practice we use at most about $200$ Legendre points in the radial direction, where the restriction remains close to $\mathcal{O}(h)$ and explicit time stepping is efficient. At higher resolutions, the annulus width $R$ can be reduced to keep $M$ in this range, as long as the mask transition remains well resolved on the Cartesian grid. For the nonlinear sine-Gordon equation, the CFL condition is more complicated and may depend on the solution itself. In practice, we found the same CFL condition as the linear wave equation to be sufficient for stability in our experiments. For operators involving higher order spatial derivatives, such as the diffusion equation, the time step size is much more restricted for an explicit time integrator. In those cases, an implicit time integrator is necessary, and this topic is left as a future work. Note that after full discretization with an explicit RK integrator, the discrete energy might see transient growth, even though the semidiscretization is energy stable. A structure-preserving or symplectic integrator is preferred if one requires energy conservation at the fully discrete level. 

\section{Numerical results}
\label{sec:results}

\subsection{Summary of diagnostics}
\label{subsec:diagnostics}
The $L^2$ and $L^\infty$ norm errors are computed both in the Fourier region $F$ and the annular region $\mathcal{A}$. We use the $H_\text{in}$-weighted and $G_\text{in}$-weighted $L^2$-seminorms \begin{equation}
    \|u_F\|_{H_\text{in}} = \left(\int_F H_\text{in}|u_F|^2 \mathrm{d}F\right)^{1/2}, \qquad \|u_{\mathcal{A}}\|_{G_\text{in}} = \left(\int_\mathcal{A} G_\text{in}|u_{\mathcal{A}}|^2 \mathrm{d}\mathcal{A}\right)^{1/2},
\end{equation} which are evaluated with spectral accuracy using the trapezoidal rule on the Cartesian grid and the GLL quadrature on the annular grid, respectively. Note that for a smooth function $u$ defined on the physical domain,  $\|u\|^2_\Omega = \|u\|^2_{H_\text{in}} +\|u\|^2_{G_\text{in}}$. The $L^\infty$ norm is computed as the maximum absolute value of the error in each region. 

The energy functional of a given solution variable $u$ is computed as \begin{equation}
    \mathcal{E}[u](t) = \frac{1}{2}\left(\int_F H_\text{in}|u_F|^2 \mathrm{d}F + \int_\mathcal{A} G_\text{in}|u_{\mathcal{A}}|^2 \mathrm{d}\mathcal{A}\right).
\end{equation} The relative energy drift $|\mathcal{E}[u](t) - \mathcal{E}[u](0)|/\mathcal{E}[u](0)$ is used to measure energy conservation over time of the numerical solution. For the sine-Gordon equation, the potential energy term $\int_\Omega (1-\cos u)/c^2\, \mathrm{d}\Omega$ is added to $\mathcal{E}$.

The overlap mismatch between the Fourier and annular representations is computed as \begin{equation}
    \text{Overlap Mismatch} = \left\|H_\text{in} G_\text{in} u_F - P^{\mathcal{A}}_F H_\text{in} G_\text{in} u_{\mathcal{A}}\right\|_2.
\end{equation} This quantity measures how well the two representations agree in the overlapping region, as measured on the Fourier grid.

\subsection{One-dimensional advection}
\label{subsec:results-1d-advection}

In this section, we validate the convergence of the apodized spectral method for the one-dimensional advection equation. We consider a manufactured solution of the form $u(x,t) = \sin(x-ct)$ on the domain $\mathbb{T}\backslash \{4\}$ with a Dirichlet boundary condition at $x=4$ on the inflow side. The initial condition is set to $u(x,0) = \sin(x)$, and the advection speed is chosen as $c=1$.

In this example, we vary the resolution of the Cartesian grid from 96 to 512, and keep the average Legendre grid spacing exactly half of the Cartesian grid spacing. This ratio is denoted as $\lambda=0.5$. The time step is chosen to be $10^{-4}$, small enough to ensure that the temporal error is negligible compared to the spatial error. The simulation is run until $t=0.25$, and the $L^2$ and $L^\infty$ norm errors are computed in both the Fourier region $F$ and the annular region $\mathcal{A}$. In this 1D example, we fix the bandwidth of the heaviside function to be $11.0$. Later in all the 2D examples, we will choose the optimal bandwidth based on the spatial resolution (see \cref{subsec:smooth-masks}).

\begin{figure}[htbp]
\centering
\begin{subfigure}[t]{0.48\textwidth}
\centering
\includegraphics[width=\linewidth]{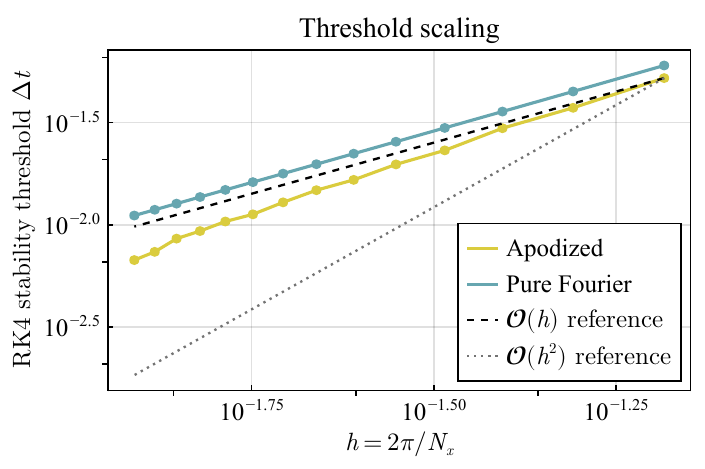}
\caption{RK4 time step threshold.}
\label{fig:adv_cfl}
\end{subfigure}\hfill
\begin{subfigure}[t]{0.48\textwidth}
\centering
\includegraphics[width=\linewidth]{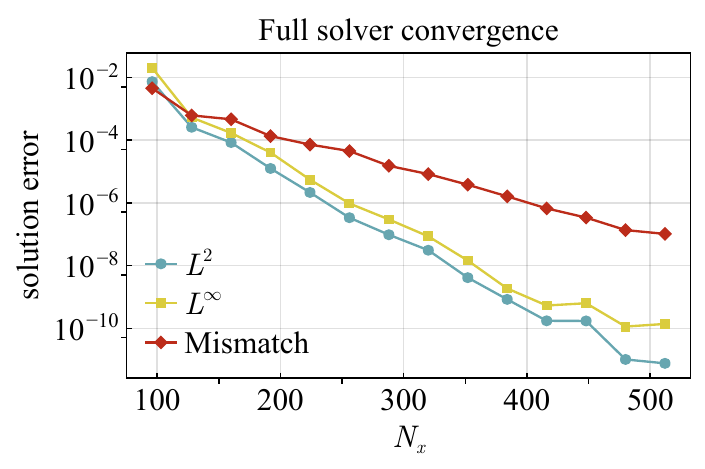}
\caption{Convergence at $t=0.25$.}
\label{fig:adv_conv}
\end{subfigure}
\caption[One-dimensional advection: time step threshold and convergence]{One-dimensional advection. (a) Time step threshold calculated based on the CFL condition for different spatial resolutions. For moderate $h$, the CFL constraint is slightly more strict than $\mathcal{O}(h)$, but still considerably relaxed than $\mathcal{O}(h^2)$. (b) The solution error at $t=0.25$ shows spectral convergence as the spatial resolution increases. The mismatch error also decays exponentially but with a different rate, because $\Hinterior \Ginterior$ has a heavier tail than $\Hinterior$ in the frequency space.}
\label{fig:adv-1d}
\end{figure}
Results are shown in \Cref{fig:adv_op_conv} (in the supplementary materials) and \Cref{fig:adv_conv}, demonstrating spectral convergence for both the operator error and the solution of the 1D advection equation at $t=0.25$.

\subsection{Two-dimensional advection}
\label{subsec:results-2d-advection}
\begin{figure}[htbp]
\centering
\begin{subfigure}[t]{0.8\textwidth}
\centering
\includegraphics[width=\linewidth]{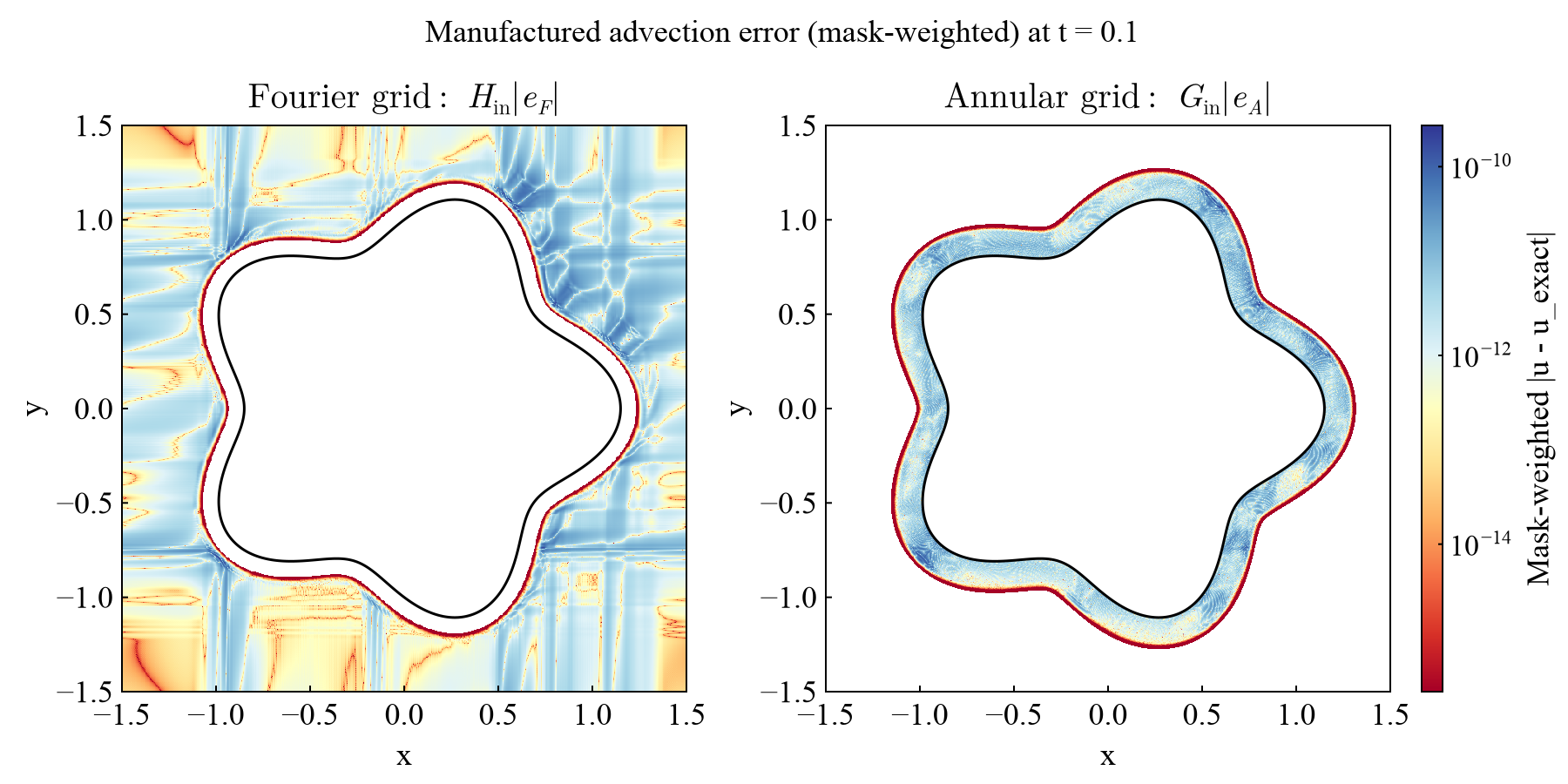}
\caption{Solution error on $F$ and $\mathcal{A}$ at time $T=0.1$ for exterior problem at $N_x=768$.}
\label{fig:adv_mms_snapshots}
\end{subfigure}
\begin{subfigure}[t]{0.48\textwidth}
\centering
\includegraphics[width=\linewidth]{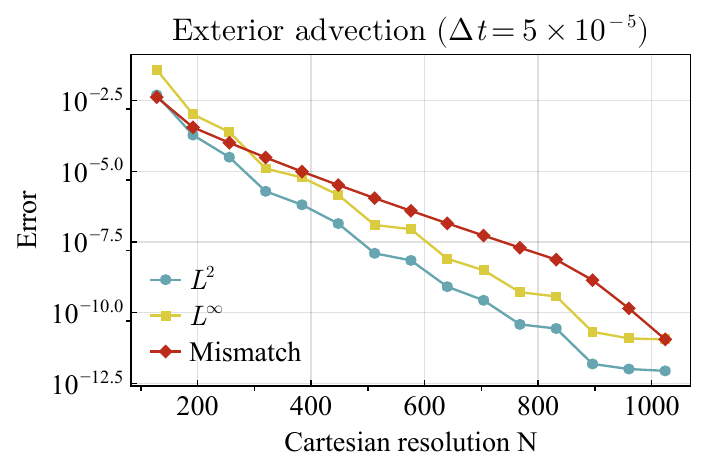}
\caption{Convergence of the exterior problem.}
\label{fig:adv_mms_ext}
\end{subfigure}
\begin{subfigure}[t]{0.48\textwidth}
\centering
\includegraphics[width=\linewidth]{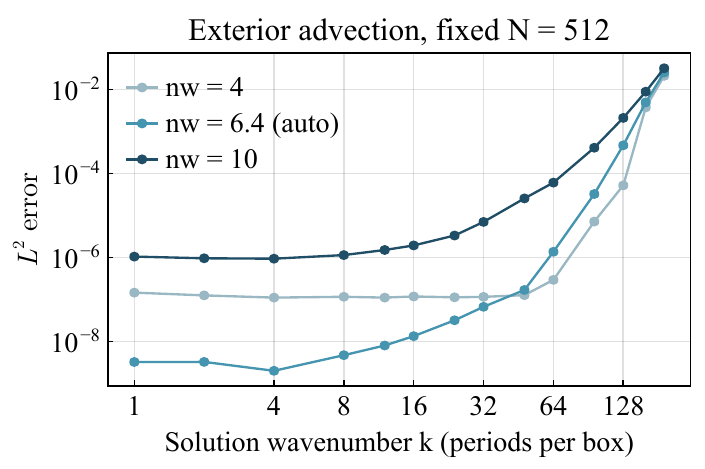}
\caption{Numerical errors for different $k$ at $N_x=512$.}
\label{fig:adv_mms_int}
\end{subfigure}\hfill
\caption{Top: the pointwise error of the exterior problem multiplied by the Heaviside masks $\Hinterior$ and $\Ginterior$ with resolution $N_x=768$ at time $T=0.1$ with $\Delta t=5\times 10^{-5}$. Bottom left: Convergence of the reconstructed solution of the apodized spectral method for a 2D advection equation using a method of manufactured solutions, posed on the exterior (\cref{fig:adv_mms_ext}) of the star-shaped boundary. Both the $L^2$ and $L^\infty$ solution errors and the overlap mismatch converge spectrally. Bottom right: $L^2$ errors for different $k$ values on the $N_x=512$ grid with different choices of Heaviside mask bandwidths $n_w$. The choice $n_w=6.4$ is quasi-optimal at this geometry and resolution. For all $n_w$ values, the error first plateaus, then increases as $k$ increases.}
\end{figure}
Next, we validate the convergence of the apodized spectral method for the two-dimensional advection equation. We consider a star-shaped closed curve 
\begin{equation}
    \Gamma(s) = \begin{bmatrix}
        (1 + 0.15\cos(5s)) \cos(s) \\
        (1 + 0.15\cos(5s)) \sin(s)
    \end{bmatrix}
\end{equation}
and a periodic box $[-2, 2]^2$. The curve $\Gamma(s)$ partitions the box into an interior star region $\Omega_-$ and an exterior region $\Omega_+$. We perform a method of manufactured solutions test on the apodized spectral method for the exterior problem. The manufactured solution is of the form $u(x,y,t) = \sin(0.5k\pi(x-t))\sin(0.5k\pi(y-t))$ and the velocity field is chosen to be a constant advection field $\mathbf{v} = (1, 1)$. The initial condition is set to $u(x,y,0) = \sin(0.5\pi x)\sin(0.5\pi y)$. 
We first fix $k=1$ and vary the spatial resolution of the Cartesian grid from $160\times 160$ to $1024\times 1024$. The azimuthal resolution $N_\theta$ and the radial resolution $M$ of the annular grid are adapted to keep the average Legendre--Fourier grid $1.8$ times finer than the Cartesian grid. The time step is chosen to be $10^{-4}$, small enough to ensure that the temporal error is negligible compared to the spatial error. The simulation is run until $t=0.1$, and the $L^2$- and $L^\infty$-norm errors are computed for the reconstructed solution, as well as the overlap mismatch in the overlapping region. 

The snapshots in \Cref{fig:adv_mms_snapshots} show the pointwise error of the exterior problem with resolution $N_x=768$ at time $T=0.1$. \Cref{fig:adv_mms_ext} demonstrates that, similarly to 1D, spectral convergence is obtained for the 2D advection equation. The solution error decreases rapidly as the spatial resolution increases, and the overlap mismatch also decays spectrally, although more slowly than the $L^2$ error. In addition, we plot the $L^2$ error for different values of $k$ at resolution $N_x=512$, with different choices of Heaviside mask bandwidth $nw$. Note that for moderate spatial frequencies, the numerical errors plateau and are largely due to resolving the Heaviside masks. For high frequency problems ($k\geq 128$), the error increases substantially at the present resolution of $N_x = 512$, and increasing spatial resolution is needed to fully resolve the solution.

\subsection{Two-dimensional wave equation}
\label{subsec:results-2d-wave}
\subsubsection{Method of manufactured solution result}
\begin{table}[]
    \centering
\begin{tabular}{c|cc|c|c|c|c}
$N$ & $N_\theta$ & $M$ & $\varepsilon_2^{F}$ & $\varepsilon_\infty^{F}$ & $\varepsilon_2^{\mathcal{A}}$ & $\varepsilon_\infty^{\mathcal{A}}$ \\ \hline
128 & 240        & 18  & 3.47e-05            & 5.59e-04                 & 2.13e-04                      & 2.12e-03                           \\
192 & 360        & 26  & 6.59e-06            & 1.61e-04                 & 6.78e-05                      & 1.07e-03                           \\
256 & 480        & 35  & 4.91e-07            & 1.43e-05                 & 8.86e-06                      & 1.44e-04                           \\
320 & 576        & 43  & 2.19e-08            & 5.95e-07                 & 6.01e-07                      & 1.13e-05                           \\
384 & 720        & 52  & 6.00e-09            & 2.00e-07                 & 1.32e-07                      & 2.57e-06                           \\
448 & 810        & 60  & 7.12e-09            & 2.41e-07                 & 7.46e-08                      & 2.11e-06                           \\
512 & 960        & 69  & 7.01e-10            & 2.56e-08                 & 1.07e-08                      & 2.67e-07                           \\
576 & 1080       & 78  & 4.07e-11            & 1.84e-09                 & 5.35e-10                      & 1.54e-08                           \\
640 & 1152       & 86  & 2.02e-12            & 5.43e-11                 & 5.03e-11                      & 1.47e-09                           \\
704 & 1280       & 95  & 1.08e-12            & 7.58e-11                 & 1.46e-11                      & 6.66e-10                          
\end{tabular}
\caption{Convergence of the apodized spectral method for the 2D wave equation using a method of manufactured solutions. The table shows the $L^2$ and $L^\infty$ norm errors in both the Fourier region $F$ and the annular region $\mathcal{A}$ for different resolutions of the Cartesian grid $N$. The azimuthal resolution $N_\theta$ and radial resolution $M$ of the annular grid are also listed. Spectral convergence is observed as the resolution increases. \label{tab:mms-conv}}
\end{table}
In this test case, we set up a manufactured solution on a simple but nontrivial domain $\Omega$. The computational domain is taken as a periodic box $[0, 2\pi)^2$, and the PDE is defined on the exterior of a unit circle centered at $[\pi, \pi]$ as \begin{equation}
    \begin{cases}
        \partial_t \phi = c^2 \nabla \cdot \mathbf{v} + S_\phi\\
        \partial_t \mathbf{v} = \nabla \phi
    \end{cases}\quad \text{in }\Omega
\end{equation}
with Dirichlet boundary data taken from the manufactured solution on $\partial \Omega$. The manufactured solution is set to be \begin{align}
    \phi(x,y,t) =&\ \cos x\cos y\cos t, \\
    V_x(x,y,t) =&\ -\sin x\cos y\sin t, \\
    V_y(x,y,t) =&\ -\cos x\sin y\sin t, 
\end{align}
the velocity profile is set as $c=1.0$, and the source term is computed to be \begin{equation}
    S_\phi(x,y,t) = (2c^2 - 1)\cos x\cos y\sin t.
\end{equation}
The annular domain in this example is taken to be $R=0.43$, and the ratio between the average grid width on the annulus and the grid width of the background Cartesian grid is fixed to be $2.0$. We may then take the resolution $N_x$ of the background Cartesian grid as a reference resolution of the entire discretization. The time step size is taken to be $\Delta t=10^{-4}$. We observe that the $L^2$ norm error on both the background grid $\varepsilon_2^F$ and the annular grid $\varepsilon_2^{\mathcal{A}}$ to converge spectrally fast, as is shown in Table~\ref{tab:mms-conv}. The annular grid error is larger than the Cartesian grid error by a roughly constant factor, and both converge at the same rate. As shown in the previous example, the convergence rate is governed by the harder of two resolution requirements: resolving the smooth mask transition, whose width is set by $R$ and $n_w$, and resolving the solution itself. For the low-frequency manufactured solution considered here, the mask transition dominates, which is why relatively fine grids are needed to reach machine precision. For solutions with structure finer than the mask transition, the solution dominates and the method inherits the spectral convergence of the underlying Fourier and Fourier--Legendre discretizations. A similar result is observed for the $L^\infty$ norm error $\varepsilon_\infty^F$ and $\varepsilon_\infty^{\mathcal{A}}$. An additional test with a smoothly varying wave speed inside an ellipse is reported in \cref{sec:sm-ellipse}.
\subsubsection{Discontinuous-coefficient wave equation}
Since the numerical discretization on the annular grid is equivalent to a discontinuous Galerkin (DG) discretization with one single element, we can easily switch the boundary condition on $\Gamma$ to an interface condition. Hence, we may solve the wave equation with piecewise smooth coefficients that are discontinuous across an interface $\Gamma$. The interface condition is easily imposed using the standard discontinuous Galerkin approach.

In this test, we solve such an interface problem on a 2D gyroid lattice domain. The domain is periodic $\mathbb{T}_{2\pi}\times \mathbb{T}_{\pi}$, with ten staggered pill-shaped regions, forming a gyroid lattice. Each pill shape is described by the following smooth closed curve:
\begin{equation}
    \mathbf{X}(s) = \begin{bmatrix}
        (R + r\cos(2s))\cos(s) \\ (R + r\cos(2s))\sin(s)
    \end{bmatrix}
\end{equation} with $R=0.3, r=0.1$. 
The wave speed is uniformly $1.0$ outside the pills, whereas it is\begin{equation}
    c_{\text{pill}}(\mathbf{x}) = 1.0 + 0.8\exp\left(-\frac{\|\mathbf{x}-\mathbf{x}_c\|^2}{2\cdot 0.48^2}\right)
\end{equation} inside the pills, $\mathbf{x}_c$ being the center of each pill. The resolution of the Cartesian grid is set to be $1536\times 768$, time step size $\Delta t=2\times 10^{-4}$, and we fix the annular grid density ratio to be $2.0$. The initial condition is a Gaussian pulse centered at $[1.5, \pi / 2]$ with $\sigma=0.05$.

\begin{figure}[htbp]
\centering
\begin{subfigure}[t]{0.49\textwidth}
    \centering
    \includegraphics[width=\linewidth]{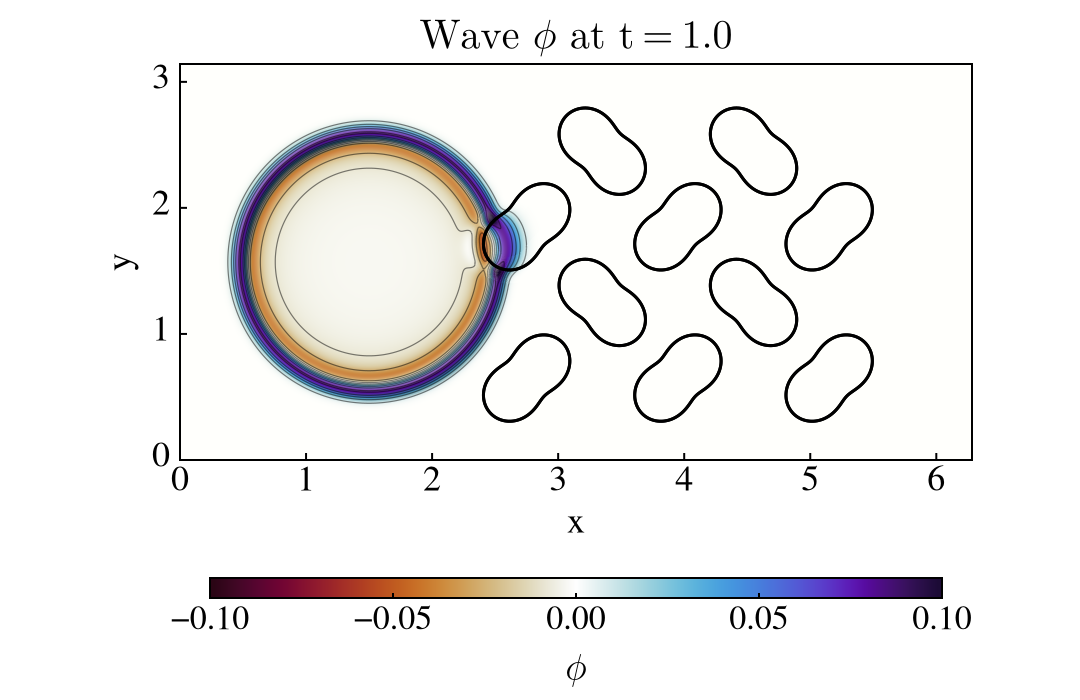}
    \end{subfigure}
    \begin{subfigure}[t]{0.49\textwidth}
    \centering
    \includegraphics[width=\linewidth]{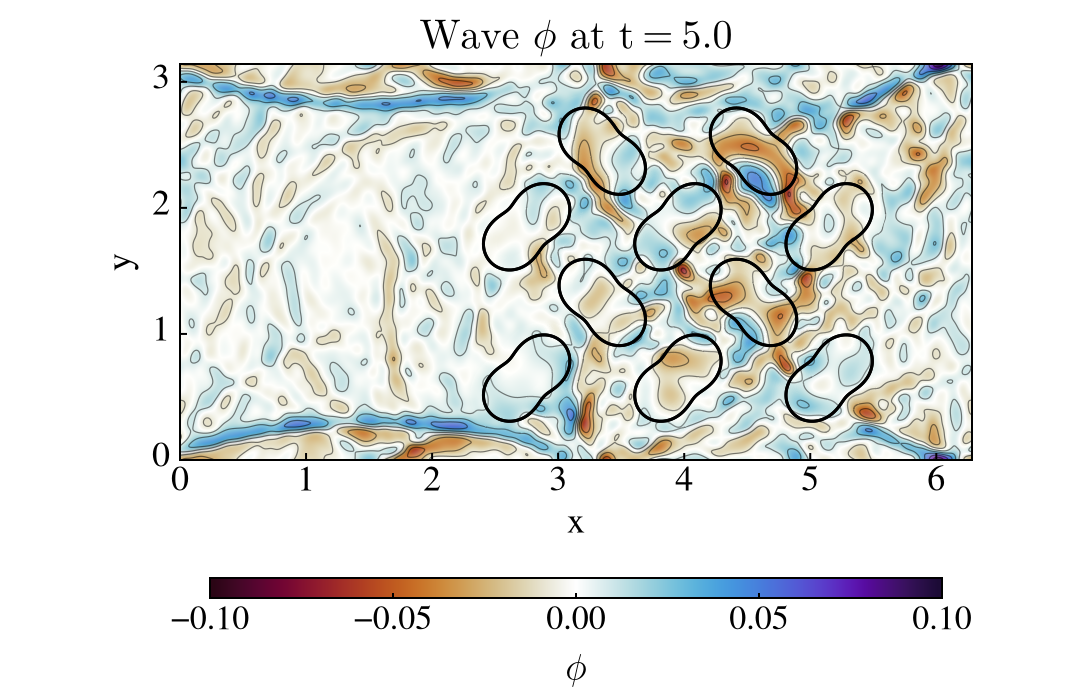}
    \end{subfigure}
    \caption{Numerical results for the discontinuous-coefficient wave equation on a 2D gyroid domain.}
    \label{fig:gyroid}
\end{figure}

\begin{figure}[htbp]
\centering
\begin{subfigure}[t]{0.48\textwidth}
    \centering
    \includegraphics[width=\linewidth]{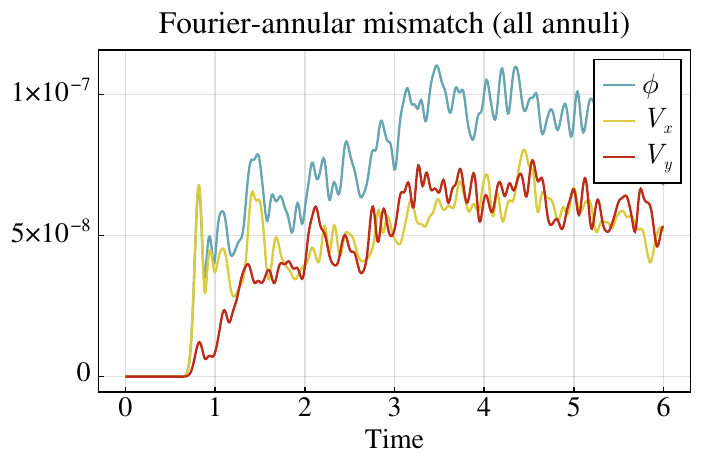}
    \end{subfigure}
    \begin{subfigure}[t]{0.48\textwidth}
    \centering
    \includegraphics[width=\linewidth]{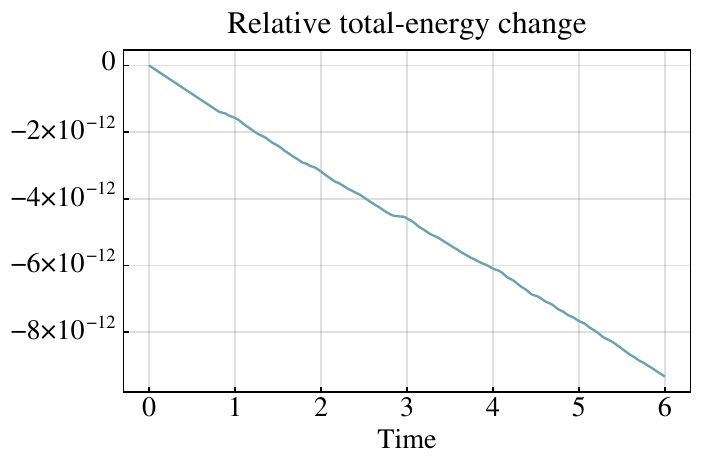}
    \end{subfigure}
    \caption{Mismatch error and total energy error of the solution of the discontinuous-coefficient wave equation on a 2D gyroid domain.}
    \label{fig:gyroid-diag}
\end{figure}

We plot the solution of the primal variable $\phi$ at times $T=1.0$ and $5.0$ in ~\cref{fig:gyroid}. As the wave approaches the first pill at $T=1.0$, it is reflected back and refracted inside the pill as expected. At later stages, the wave forms more complicated patterns as it interacts with the gyroid lattice. \Cref{fig:gyroid-diag} shows the evolution of mismatch errors for $\phi, V_x, V_y$ over time, as well as the energy error over time. Both errors remain bounded at a small level of $10^{-7}$ for mismatch, and $10^{-9}$ for energy.

\subsubsection{A free space problem with perfectly matched layer}
Many practical applications require solving the wave equation in an unbounded domain around one or more objects. This is typically achieved by introducing an absorbing boundary condition. The perfectly matched layer (PML) provides an absorbing outer boundary so that the
periodic Cartesian domain behaves like free space: outgoing waves are damped to machine precision before re-entering from the opposite side.

We use the unsplit ADE (Auxiliary Differential Equation) PML, which extends
the 3-field system $(\phi, V_x, V_y)$ to 5 fields by adding auxiliary
absorption variables $(q_x, q_y)$:
\begin{align}
    \partial_t \phi  &= c^2(\partial_x V_x + \partial_y V_y + q_x + q_y)\\
    \partial_t V_x &= \partial_x \phi - \sigma_x V_x, \qquad
   \partial_t V_y = \partial_y \phi - \sigma_y V_y
    \\
    \partial_t q_x &= -\sigma_x \partial_x V_x - \sigma_x q_x, \qquad
   \partial_t q_y = -\sigma_y \partial_y V_y - \sigma_y q_y
\end{align}

The damping profiles $\sigma_x(x,y),\ \sigma_y(x,y)$ are built from the same C$^\infty$ DPSS-Chebyshev step function used for masking, so the layer is spectrally smooth.

\begin{figure}
    \centering
    \includegraphics[width=0.9\linewidth]{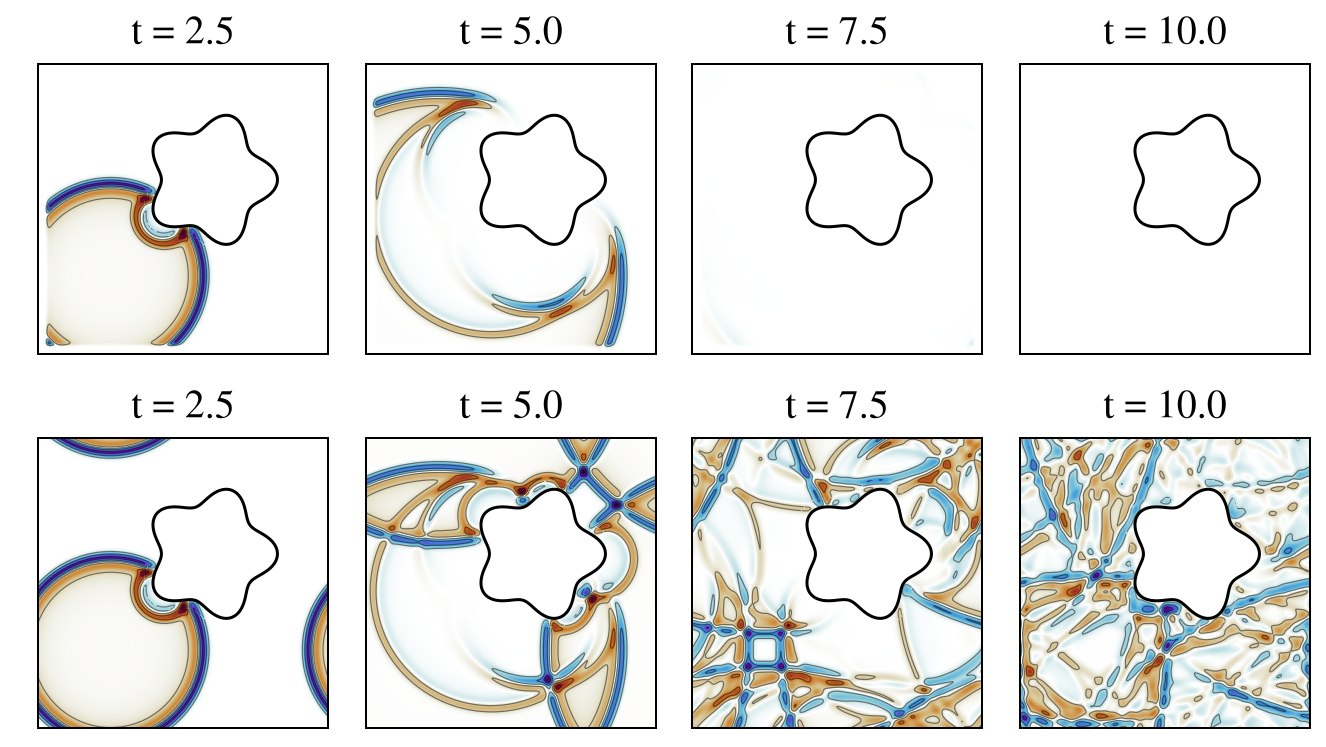}
    \caption{Top row: snapshots of the solution field $\phi(\mathbf{x}, t)$ at different time $t$ for the exterior wave problem with a star-shaped obstacle and a Gaussian pulse. The PML is applied to the outer boundary of the computational domain. Bottom row: the same problem, but with periodic boundary condition. }
    \label{fig:wavenccpml}
\end{figure}

We consider an exterior wave problem with a star-shaped obstacle, and a Gaussian pulse is initialized in the free space region. The Cartesian grid resolution is chosen to be $768\times 768$. The PML is applied to the outer boundary of the computational domain. Compared to the periodic solver, we observe that the outgoing waves are absorbed by the PML without significant reflection, and the solution behaves as if it were in an unbounded domain (Figure~\ref{fig:wavenccpml}).

\subsection{2D sine-Gordon}
\label{subsec:results-2d-sine-gordon}
\subsubsection{Manufactured solution result}
We consider a unit circle immersed in a periodic box of sidelength $L=2.5$. We validate the sine-Gordon solver with the smooth manufactured solution
\begin{align}
    u   &= A\cos(kx)\cos(ky)\sin(t), \\
    \phi &= A\cos(kx)\cos(ky)\cos(t), \\
    V_x  &= -Ak\sin(kx)\cos(ky)\sin(t),\\
    V_y  &= -Ak\cos(kx)\sin(ky)\sin(t),
\end{align}
where $k = 2\pi/L$. Because $\mathbf{V} = \nabla u$, we have $\nabla\cdot\mathbf{V} = -2k^2 u$. For sine-Gordon, the source
\begin{equation}
    S = (2 c^2 k^2 - 1)u + \sin(u)
\end{equation}
forces the exact solution to satisfy $u_{tt} = c^2\Delta(u) - \sin(u) + S$.

\begin{table}[]
\centering
\begin{tabular}{c|c|c|c|c|c}
$N$ & $\varepsilon_2(u)$ & $\varepsilon_2(\phi)$ & $\varepsilon_2^{\mathcal{A}}(\phi)$ & $\varepsilon_\infty(u)$ & $\varepsilon_\infty(\phi)$ \\ \hline
128 & 1.298e-07          & 1.897e-06             & 2.675e-06                           & 2.919e-06               & 1.254e-04                  \\
192 & 1.663e-09          & 2.399e-08             & 3.554e-08                           & 1.228e-07               & 2.934e-06                  \\
256 & 2.491e-11          & 4.032e-10             & 5.649e-10                           & 1.161e-08               & 2.718e-07                  \\
320 & 1.992e-12          & 4.818e-11             & 4.721e-11                           & 2.124e-09               & 5.603e-08                  \\
384 & 1.137e-13          & 2.371e-12             & 2.629e-12                           & 3.077e-10               & 6.554e-09                  \\
448 & 5.103e-15          & 3.089e-13             & 5.263e-13                           & 2.316e-11               & 5.679e-10                  \\
512 & 4.213e-15          & 4.845e-13             & 8.572e-13                           & 9.652e-13               & 3.366e-11                 
\end{tabular}
\caption{Convergence of the apodized spectral method for the 2D sine-Gordon equation using a method of manufactured solutions. The table shows the $L^2$ and $L^\infty$ norm errors for the solution variable $u$ and its time derivative $\phi$ in both the Fourier region $F$ and the annular region $\mathcal{A}$ for different resolutions of the Cartesian grid $N$. Spectral convergence is observed as the resolution increases. \label{tab:sine-gordon-conv}}
\end{table}

By varying the spatial resolution of the Cartesian grid from $128\times 128$ to $512\times 512$, we observe that the $L^2$ and $L^\infty$ norm errors for both $u$ and $\phi$ converge spectrally fast, as shown in Table \ref{tab:sine-gordon-conv}. The annular grid error is comparable to the Cartesian grid error at all resolutions. This demonstrates that the apodized spectral method can handle smooth nonlinear hyperbolic dynamics without modifying the geometric part of the method. An additional cross-validation against a pure Fourier solver for a kink--antikink configuration is reported in \cref{sec:sm-kink}.

\subsubsection{Gaussian pulse inside a star}
\begin{figure}[htbp]
\centering
\begin{subfigure}[t]{0.9\textwidth}
    \centering
    \includegraphics[width=\linewidth]{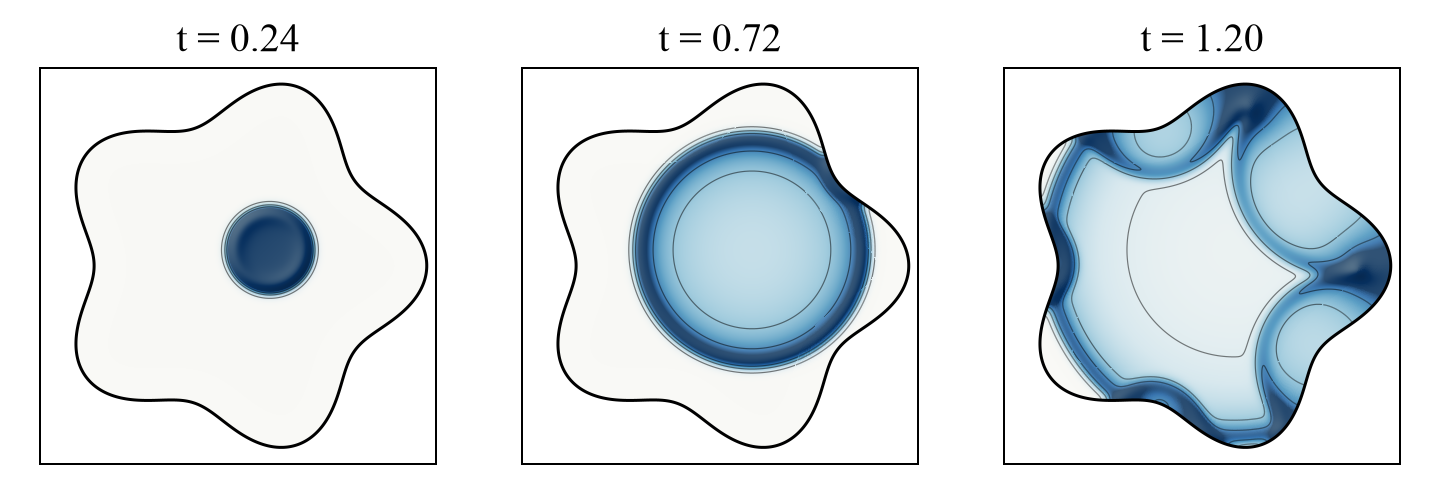}
    \caption{Solution to the Gaussian pulse problem inside a star-shaped domain at resolution $N_x=768$.}
    \label{fig:gaussian-pulse-evolution}
    \end{subfigure}\hfill
    \begin{subfigure}[t]{0.48\textwidth}
    \includegraphics[width=\linewidth]{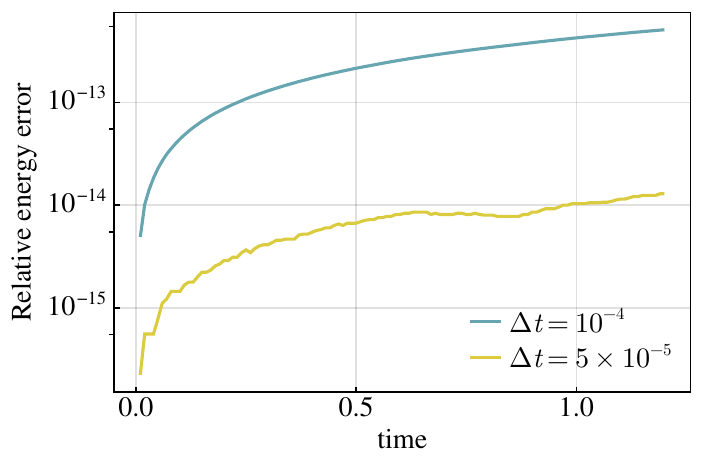}
    \caption{Energy error over time.}
    \label{fig:gaussian-pulse-energy}
    \end{subfigure}
    \begin{subfigure}[t]{0.48\textwidth}
    \includegraphics[width=\linewidth]{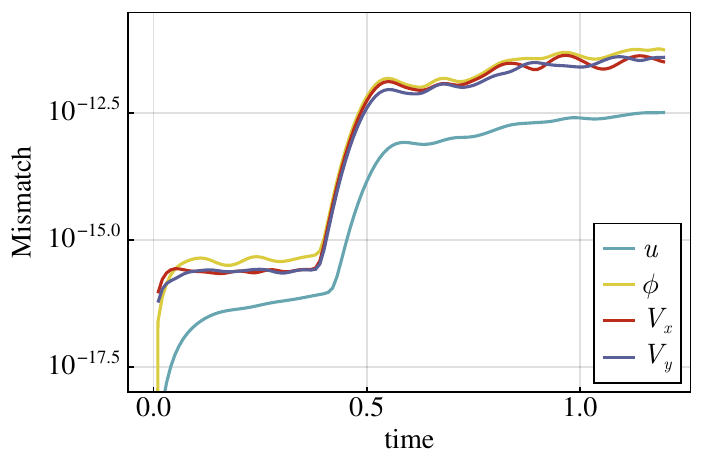}
    \caption{Mismatch error over time.}
    \label{fig:gaussian-pulse-mismatch}
    \end{subfigure}\hfill
    \caption{Numerical results for the Gaussian pulse problem inside a star-shaped domain. The top panel shows the evolution of the solution field $u$ at different time instances. The bottom panel shows the energy error and the mismatch error between the annular grid and the Cartesian grid over time, demonstrating that the solver maintains energy conservation and low mismatch error even under considerable nonlinear effects.}
    \label{fig:gaussian-pulse-results}
\end{figure}

As a final test case, we consider the sine-Gordon equation inside a star-shaped domain with a strong Gaussian pulse initial condition. The star-shaped domain boundary is parametrized by \begin{equation}
    \Gamma(s) = \begin{bmatrix}
        (1.05 + 0.14\cos(5s)) \cos(s) \\
        (1.05 + 0.14\cos(5s)) \sin(s)
    \end{bmatrix}.
\end{equation}
The domain is defined by a star-shaped curve, and we apply homogeneous Dirichlet boundary conditions on the boundary of the star. The initial condition is a Gaussian pulse in the $\phi$ component:
\begin{align}
    u(\mathbf{x}, 0) &= V_x(\mathbf{x}, 0) = V_y(\mathbf{x}, 0) = 0, \\
    \phi(\mathbf{x}, 0)& = A\exp(-\|\mathbf{x} - \mathbf{x}_0\|^2 / \sigma^2), 
\end{align} where $A=100$, $\mathbf{x}_0=[0.2, 0.1]^\top$, and $\sigma=0.05$. The Cartesian grid resolution is chosen to be $N_x=768$, and the annular grid is chosen to have an average grid spacing that is $1.8$ times finer than the Cartesian grid. The time step is set to $\Delta t=10^{-4}$. The simulation is run until $t=1.2$, and we observe the propagation of the Gaussian pulse within the star-shaped domain. Under this strong Gaussian pulse, the solution admits considerable nonlinear effects from the nonlinear source term. Nevertheless, the solver preserves the energy up to a small error of order $10^{-12}$, and the mismatch between the annular grid and the Cartesian grid remains small, at the level of discretization error. The results demonstrate that the apodized spectral method can handle nonlinear hyperbolic dynamics in complex geometries while maintaining high accuracy and stability.

\subsection{Computational cost}
\label{subsec:results-cost}

In this section we examine the computational cost of our numerical scheme with respect to the Cartesian grid resolution $N_x$. The domain is set to be $\Omega=[0, 2\pi)^2 \backslash B_1(\pi, \pi)$, where $B_1(\pi, \pi)$ denotes a unit disk centered at $(\pi, \pi)$. The solver is implemented in Julia~\cite{bezanson2017julia} with \texttt{FFTW.jl} and \texttt{FINUFFT.jl}~\cite{finufft} as the FFT and NUFFT algorithm backends, respectively. All the benchmarking tests are done on an M1 Pro MacBook Pro with a single thread. The tests mainly focus on four sub-processes of the solver, namely the Fourier self-coupling term, annular-to-Fourier coupling term, Fourier-to-annular coupling term, and the annular self-coupling term.

\begin{figure}
    \centering
    \includegraphics[width=0.9\linewidth]{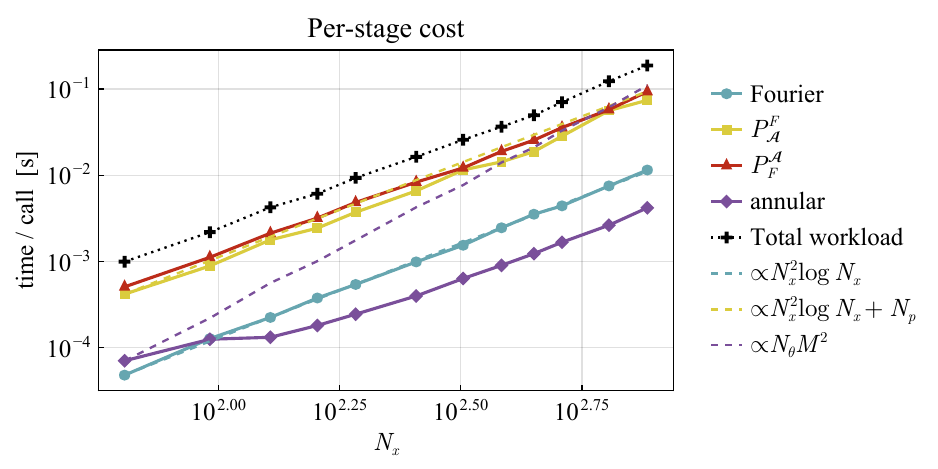}
    \caption{Computational cost of the four sub-processes and the total RHS evaluation. Notice that in practice when $M$ is not large, both diagonal terms scale as $\mathcal{O}(N_x^2 \log N_x)$, while the two coupling terms scale as $\mathcal{O}(N_x^2 \log N_x + N_p)$.}
    \label{fig:wave-scaling}
\end{figure}
The benchmark results are shown in Figure \ref{fig:wave-scaling}. For the Fourier self-coupling term, we found $t\sim \mathcal{O}(N_x^2 \log N_x)$ in the 2D test case, matching the classical scaling of the fast Fourier transform. For annular self-coupling, we observe a similar $\mathcal{O}(N_x^2 \log N_x)$ scaling instead of $\mathcal{O}(N_\theta M^2)$, where $M$ is the number of Legendre modes. This is presumably because $M$ is relatively small, and the computational cost is dominated by the azimuthal Fourier transform. The $F\rightarrow A$ and $A \rightarrow F$ coupling terms both show a $\mathcal{O}(N_x^2 \log N_x + N_p)$ scaling, where $N_p$ is the total number of grid points on the annular grid.

\section{Discussion}
\label{sec:discussion}

In this work, we develop a spectral method for complex geometries based on the concept of apodization. By smoothly truncating the solution field to zero near domain boundaries or interfaces, we can safely zero-extend the solution to a larger, regular computational domain on which a standard Fourier spectral method can be applied. To complement the apodized Fourier solution near the boundary, an annular grid is introduced, on which a Fourier--Legendre spectral method is used. Combined, the original hyperbolic PDE can be decomposed into two coupled hyperbolic PDEs with variable coefficients defined on the Fourier domain and the annular domain, respectively. This decomposition partitions the right hand side into terms that can be discretized using either the Fourier spectral method or Legendre spectral method, with super-algebraic convergence. The semidiscretization is energy stable in a weighted seminorm, and the reconstructed solution is consistent and stable in $L^2(\Omega)$ uniformly in time and resolution, yielding convergence for semi-linear hyperbolic PDEs, including the advection equation, the wave equation and the sine-Gordon equation.

We demonstrate the performance and robustness of the scheme using numerical experiments on the linear advection equation in 1D and 2D, as well as the wave equation with non-constant coefficients in 2D. Spectral accuracy is confirmed for all equations and geometries. Numerical experiments show that energy is not discretely preserved, but conservation errors remains at small values throughout the tests. The mismatch between the Fourier solution and the annular solution in the overlap region remains small as well, approximately at the level of discretization error. This convergence behavior is also observed in semilinear PDEs such as the sine-Gordon equation. Lastly, the computational cost scaling of the solver is measured. Under mild spatial resolutions, the computation time scales as $t_\text{comp}\sim \mathcal{O}(N_x^2 \log N_x + N_p)$, consistent with classical spectral methods on simple domains.

This work is limited to one- and two-dimensional (semi)linear hyperbolic PDEs. However, the same technique can be applied to more general scenarios. PDEs in three-dimensional domains can be decomposed with the exact same apodization technique, replacing the Fourier--Legendre spectral method on the annulus with a spectral discretization of a boundary-fitted shell, e.g.\ with spherical harmonics in the tangential directions for star-shaped surfaces, or multiple surface patches for general geometries. Apodization can also be used to solve parabolic and elliptic PDEs, which is under current research. This might open the door towards fast and high-order solves in complex geometries for broad ranges of advection-reaction-diffusion problems and fluid flow simulations.

\section*{Acknowledgments}
AI tools were used in the preparation of this manuscript. Specifically, Codex and Claude Code were used to assist Julia source code development. Claude was used for improving the language of the manuscript. All authors have checked and verified the accuracy of all parts of this work and assume responsibility for all content. The Flatiron Institute is a division of the Simons Foundation.

\bibliographystyle{siamplain}
\bibliography{references}

\clearpage
\def\siampretitle{Supplementary Materials: }
\headers{Apodized Spectral Method for Hyperbolic PDEs}{C. N. Shen, D. Fortunato, K. J. Burns, W. M. van Rees}
\setcounter{section}{0}
\setcounter{figure}{0}
\setcounter{table}{0}
\setcounter{equation}{0}
\setcounter{theorem}{0}
\renewcommand{\thesection}{SM\arabic{section}}
\renewcommand{\thefigure}{SM\arabic{figure}}
\renewcommand{\thetable}{SM\arabic{table}}
\renewcommand{\theequation}{SM\arabic{equation}}
\renewcommand{\thetheorem}{SM\arabic{theorem}}
\def\theHsection{SM.\arabic{section}}
\def\theHfigure{SM.\arabic{figure}}
\def\theHtable{SM.\arabic{table}}
\def\theHequation{SM.\arabic{equation}}
\def\theHtheorem{SM.\arabic{theorem}}

\begin{center}
  {\bfseries\MakeUppercase{Supplementary Materials: Apodized spectral method with energy stability for hyperbolic PDEs on smooth irregular domains}\par}
\end{center}
\vskip .11in

This supplement collects material that supports the main text: an illustration of Fourier differentiation with and without apodization (\cref{sec:sm-fourier-diff}), an illustration of the accuracy of the Legendre-to-Fourier projection (\cref{sec:sm-projection}), the stability of the reconstructed solution to linear equations and its extension to the semi-linear sine-Gordon equation (\cref{sec:sm-stability-proofs}), the construction of the smooth masks (\cref{subsec:smooth-masks}), the operator error for one-dimensional advection (\cref{sec:sm-adv-op}), a variable-coefficient wave test inside an ellipse (\cref{sec:sm-ellipse}), and an additional sine-Gordon cross-validation test (\cref{sec:sm-kink}).

\section{Fourier differentiation of apodized fields}
\label{sec:sm-fourier-diff}
This section illustrates the obstruction described in \cref{subsec:why-fourier-fails} and how apodization removes it. We take the domain $\Omega=\mathbb{T}\backslash\{4\}$ of \cref{sec:pedagogical-advection} and the function $u(x)=\sin(x)$, and differentiate it with the Fourier spectral method on a uniform grid of the periodic box. Only the grid points in $F$ are active, so the values at the grid points in $\Aexterior$ are set to zero.

\begin{figure}[htbp]
\centering
\begin{subfigure}[t]{0.9\textwidth}
    \centering
    \includegraphics[width=\linewidth]{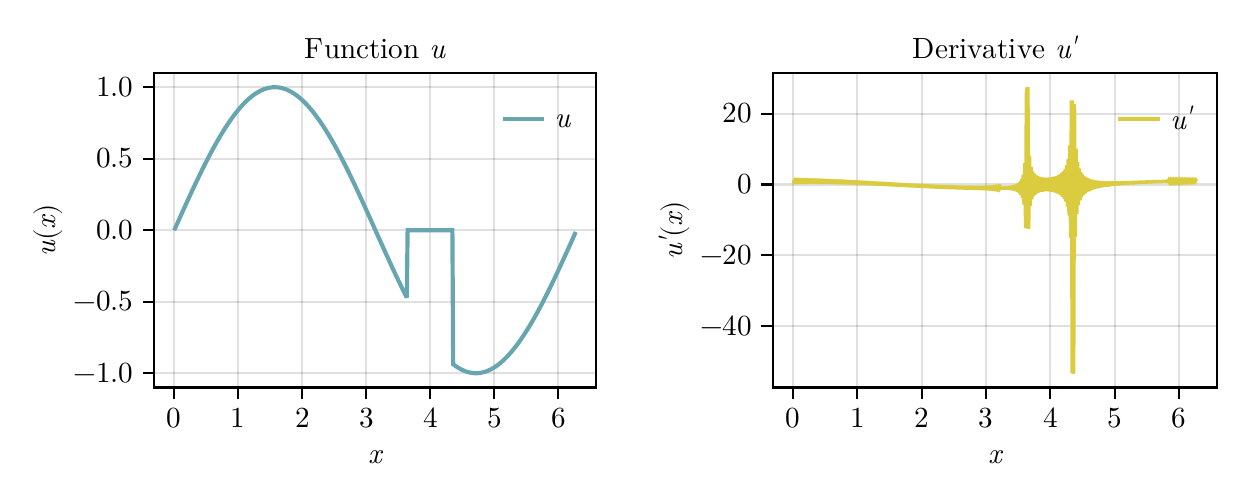}
    \caption{Direct Fourier differentiation of the zero-extended field.}
    \label{fig:derivu}
    \end{subfigure}\hfill
    \begin{subfigure}[t]{0.9\textwidth}
    \centering
    \includegraphics[width=\linewidth]{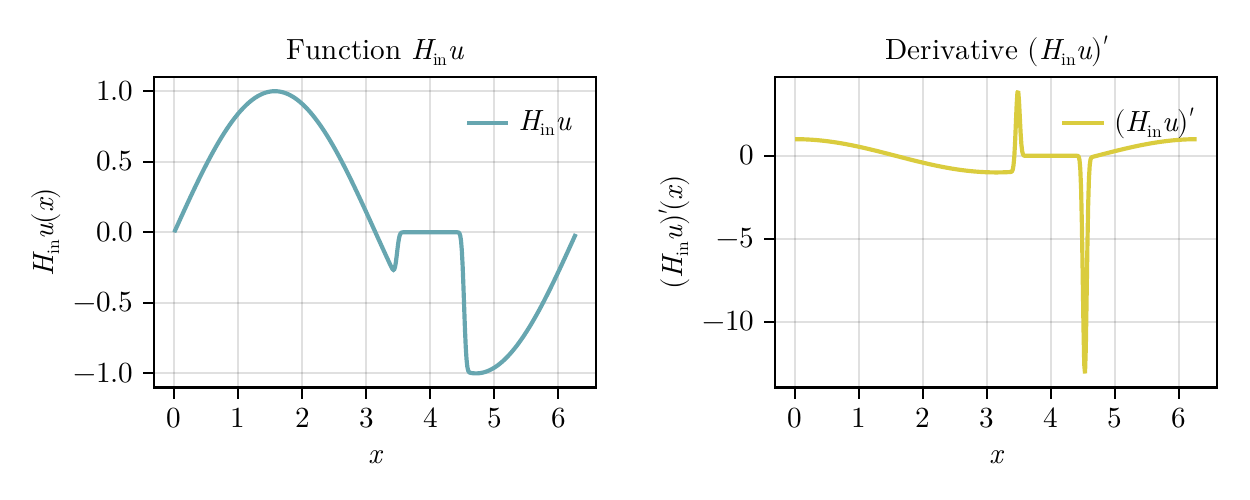}
    \caption{Fourier differentiation after multiplication by $H_{\mathrm{in}}$.}
    \label{fig:derivHu}
    \end{subfigure}
    \caption{Effect of apodization on Fourier differentiation of $u(x)=\sin(x)$. Here the domain is $\mathbb{T}\backslash \{4\}$, but Fourier grid points are only active in $F$, so we fill in zeros for all Fourier grid points inside $\Aexterior$. The direct zero extension is nonsmooth and produces Gibbs oscillations, whereas the apodized field $\Hinterior u(x)$ is smooth on the periodic box and can be differentiated accurately.}
    \label{fig:derivF}
\end{figure}

In \cref{fig:derivu}, the field itself is zero-extended. The extended function jumps at the artificial boundary of $F$, and its Fourier derivative exhibits Gibbs oscillations whose amplitude far exceeds that of $u'$ and does not diminish under grid refinement. In \cref{fig:derivHu}, the field is first multiplied by $\Hinterior$, which vanishes to all orders at the artificial boundary of $F$. The apodized field $\Hinterior u$ is smooth on the periodic box, so its Fourier derivative is free of oscillations and spectrally accurate. The derivative is large in the transition region of $\Hinterior$, but this is a property of $\partial_x(\Hinterior u)$ itself rather than a numerical artifact, and it is captured accurately as long as the mask transition is resolved by the grid.

Note that \cref{fig:derivHu} shows $\partial_x(\Hinterior u)$ rather than $u'$. The two differ in the transition region, and the missing part $\partial_x(\Ginterior u)$ is supplied by the annular unknown through the coupling term in \cref{eq:split-1d-corrected}. The sum recovers $u'$ in the Fourier region, as shown in \cref{fig:combine}. This coupling term requires a transfer from the annular grid to the Fourier grid, which is the subject of the next section.

\section{Legendre-to-Fourier projection of annular fields}
\label{sec:sm-projection}
\begin{figure}
    \centering
    \includegraphics[width=1.0\linewidth]{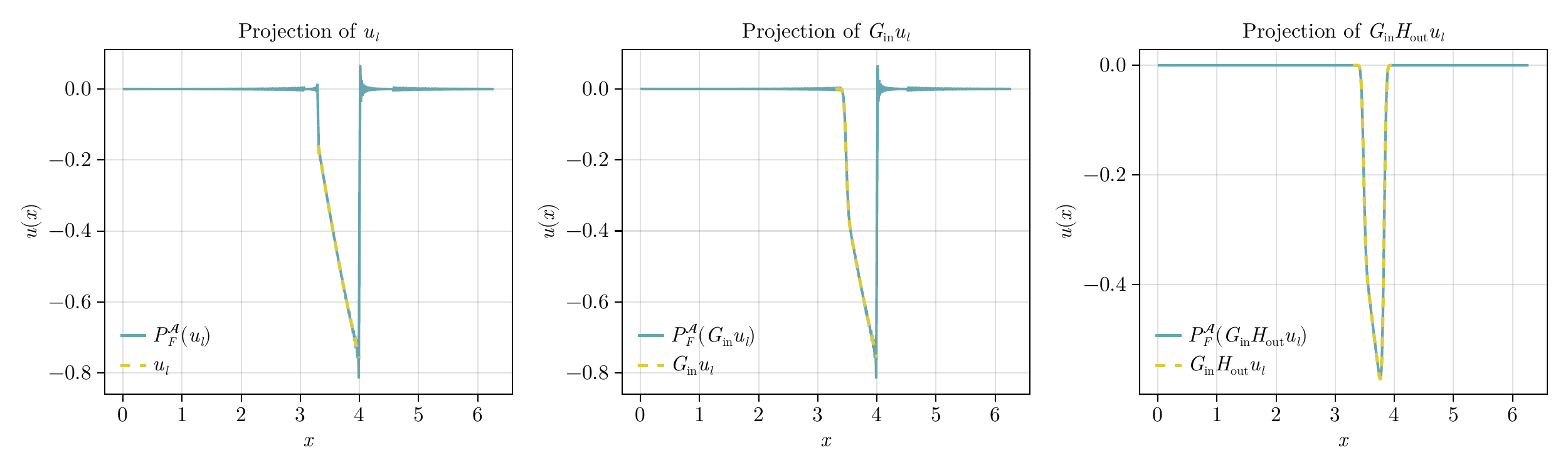}
    \caption{Annular-to-Fourier projection applied to three annular fields. Only $G_{\mathrm{in}}H_{\mathrm{out}}u_{\mathcal{A}}$ vanishes smoothly at the annular endpoints and is therefore projected with spectral accuracy.}
    \label{fig:projection}
\end{figure}

In the apodized split system~\cref{eq:split-1d-corrected}, the annulus-to-Fourier coupling term transfers the masked quantity $\Ginterior\Hexterior u_{\mathcal{A}}$ rather than $u_{\mathcal{A}}$ itself. \Cref{fig:projection} illustrates that the annular-to-Fourier projection (see \cref{subsec:adjoint-transfer}) is spectrally accurate only for annular fields whose zero extension to the periodic box is smooth.

\begingroup\color{editcolor}
\section{Stability of the reconstructed solution}
\label{sec:sm-stability-proofs}
We consider linear semidiscretizations of the form
\begin{equation}
  \partial_t U=\mathcal{L}_1\mathcal{L}_2 U+f(t),
  \qquad
  W\mathcal{L}_1+\mathcal{L}_1^\top W\preceq 0,
  \label{eq:semidiscrete-forced}
\end{equation}
where $U=[u_F;\,u_{\mathcal{A}}]$ contains the values on the Fourier and
annular grids, $\mathcal{L}_2=\diag(\Hinterior,\Ginterior)$ contains the mask
values, and $f$ collects the forcing and boundary terms. The weight matrix
$W=\diag(W_F,W_{\mathcal{A}})$ is the one of
\cref{subsec:semidiscrete-stability}, with $W_F=h^dI$ and $W_{\mathcal{A}}$
the annular mass matrix, into which the Jacobian $|J|$ of the normal-coordinate
map is absorbed, and $\|U\|_W^2=U^\top WU$. The second relation in
\cref{eq:semidiscrete-forced}, $W\mathcal{L}_1+\mathcal{L}_1^\top W\preceq 0$,
states that $\mathcal{L}_1$ is energy-stable in the $W$-weighted inner product,
i.e., $\mathbf{v}^\top W\mathcal{L}_1\mathbf{v}\le0$ for every grid vector $\mathbf{v}$. This is the
property established for the advection operator in
\cref{subsec:semidiscrete-stability}. For the wave system of
\cref{subsec:linear-wave} below, it holds when the $\phi$-block of $W$ is scaled by
$1/c^2$ and the annular discretization satisfies \cref{eq:annulus-sbp}.

To define a semidiscrete counterpart of $u_c$, let $I_F$ denote trigonometric
interpolation on the periodic box of data on the Fourier grid, with zero data
at the grid points outside $F$. Note that the Fourier-to-Legendre transfer $P_{\mathcal{A}}^F$ is $I_F$
evaluated at the annular grid points. Let $I_{\mathcal{A}}$ denote
tensor-product Fourier--Legendre interpolation on the annular grid, extended by
zero to $\Omega\setminus\mathcal{A}$ (note that $I_{\mathcal{A}}$ is a polynomial interpolation, not defined through adjoint NUFFT, so it should not be confused with
the Legendre-to-Fourier transfer $P_F^{\mathcal{A}}$). The reconstructed semidiscrete solution
is
\begin{equation}
  u_{c,h}=\mathcal{R}U := I_F\big[\Hinterior u_F\big]
  + I_{\mathcal{A}}\big[\Ginterior u_{\mathcal{A}}\big]
  \quad\text{on }\Omega .
  \label{eq:discrete-reconstruction}
\end{equation}
The masks are applied before interpolation because $\Hinterior u_F$ and
$\Ginterior u_{\mathcal{A}}$ are the fields whose zero extensions are smooth.

\begin{lemma}
\label{lem:weighted-energy}
Let $E_h[U]=\frac{1}{2}U^\top W\mathcal{L}_2U=\frac12\|\mathcal{L}_2^{1/2}U\|_W^2$
be the discrete weighted energy. Then solutions of \cref{eq:semidiscrete-forced}
satisfy
\begin{equation*}
  \|\mathcal{L}_2^{1/2}U(t)\|_W\le\|\mathcal{L}_2^{1/2}U(0)\|_W
  +\int_0^t\|\mathcal{L}_2^{1/2}f(s)\|_W\,\mathrm{d}s .
\end{equation*}
\end{lemma}

\begin{proof}[Proof]
Let $V=\mathcal{L}_2U$. Since $W\mathcal{L}_2=\mathcal{L}_2^{1/2}W\mathcal{L}_2^{1/2}$,
differentiating $E_h$ along solutions of \cref{eq:semidiscrete-forced} gives
\begin{align*}
  \frac{\mathrm{d}E_h}{\mathrm{d}t}
  &= V^\top W\mathcal{L}_1V + V^\top Wf
  = \frac{1}{2} V^\top\big(W\mathcal{L}_1+\mathcal{L}_1^\top W\big)V
    +(\mathcal{L}_2^{1/2}U)^\top W(\mathcal{L}_2^{1/2}f)\\
  &\le \|\mathcal{L}_2^{1/2}U\|_W\,\|\mathcal{L}_2^{1/2}f\|_W ,
\end{align*}
where the inequality follows from the energy-stability condition in
\cref{eq:semidiscrete-forced} and the Cauchy--Schwarz inequality. Since
$\|\mathcal{L}_2^{1/2}U\|_W=\sqrt{2E_h}$, we get
$\frac{\mathrm{d}}{\mathrm{d}t}\sqrt{2E_h}\le\|\mathcal{L}_2^{1/2}f\|_W$. Integrating in time proves the lemma.
\end{proof}

\begin{lemma}
\label{lem:reconstruction-bound}
Let $C_J=\max_{\mathcal{A}}|J|/\min_{\mathcal{A}}|J|$. Then
$\|\mathcal{R}U\|_{L^2(\Omega)}^2\le 4C_J\,E_h[U]$ for every semidiscrete
state $U$.
\end{lemma}
\begin{proof}[Proof]
We prove the slightly sharper bound
\begin{equation*}
  \|\mathcal{R}U\|_{L^2(\Omega)}^2\le 2\big(\|\Hinterior u_F\|_{W_F}^2
  +C_J\|\Ginterior u_{\mathcal{A}}\|_{W_{\mathcal{A}}}^2\big).
\end{equation*}
The lemma follows from this bound because $C_J\ge1$ and because
$0\le\Hinterior,\Ginterior\le1$ implies
$\|\Hinterior u_F\|_{W_F}^2\le u_F^\top W_F\Hinterior u_F$, and similarly on the
annulus. By the inequality $(a+b)^2\le 2a^2+2b^2$, it suffices to bound the two
terms in \cref{eq:discrete-reconstruction} separately.

For the Fourier term, let $p=I_F[g]$, where $g$ is the zero-extended grid
function $\Hinterior u_F$. By the discrete Parseval identity,
$\|p\|_{L^2(\mathbb{T}^d)}^2\le h^d\sum_j|g_j|^2$, with equality except for the
Nyquist modes, whose continuous norm is half of the discrete one. Restricting $p$
to $\Omega$ can only decrease its norm, and $g$ vanishes outside $F$, so
$\|p\|_{L^2(\Omega)}^2\le\|\Hinterior u_F\|_{W_F}^2$.

For the annular term, let $q=I_{\mathcal{A}}[g]$ with $g=\Ginterior u_{\mathcal{A}}$.
In the reference coordinates $(\xi,\eta)$, $q$ is a polynomial of degree at most
$M-1$ in $\xi$ and a trigonometric interpolant in $\eta$. Let $\omega_k$ denote
the products of the Gauss--Legendre and trapezoidal weights in the reference
coordinates, so that $W_{\mathcal{A}}=\diag\big(\omega_k|J(\mathbf{x}_k)|\big)$.
Then
\begin{align*}
  \|q\|_{L^2(\mathcal{A})}^2&=\iint |q|^2|J|\,\mathrm{d}\xi\,\mathrm{d}\eta
  \le \max|J|\iint|q|^2\,\mathrm{d}\xi\,\mathrm{d}\eta\\
  &\le \max|J|\sum_k\omega_k|q(\mathbf{x}_k)|^2
  \le C_J\,\|g\|_{W_{\mathcal{A}}}^2 ,
\end{align*}
where the second inequality holds because Gauss--Legendre quadrature with $M$
points integrates $|q|^2$ (degree $2M-2$) exactly in $\xi$, and the trapezoidal
rule satisfies the same Parseval inequality in $\eta$.
\end{proof}

\begin{theorem}
\label{thm:true-norm-stability}
Suppose $U$ solves \cref{eq:semidiscrete-forced}. Then for all $t\ge0$, the
reconstructed solution satisfies
\begin{equation}
  \|u_{c,h}(t)\|_{L^2(\Omega)}
  \le\sqrt{2C_J}\left(\|\mathcal{L}_2^{1/2}U(0)\|_W
  +\int_0^t\|\mathcal{L}_2^{1/2}f(s)\|_W\,\mathrm{d}s\right),
  \label{eq:true-norm-stability}
\end{equation}
where $C_J\le(1+\kappa_{\max}R)/(1-\kappa_{\max}R)$ and
$\kappa_{\max}=\max_s|\kappa(s)|$.
\end{theorem}

\begin{proof}[Proof]
By \cref{lem:reconstruction-bound},
we have $\|u_{c,h}(t)\|_{L^2(\Omega)}\le\sqrt{2C_J}\,\|\mathcal{L}_2^{1/2}U(t)\|_W$, and
\cref{lem:weighted-energy} bounds the right-hand side by the right-hand side of
\cref{eq:true-norm-stability}. For the bound on $C_J$, observe that the Jacobian
of the normal-coordinate map is $|J|=\phi_0|1-\kappa(s)r|$ for $r\in[0,R]$.
Since $R<1/\kappa_{\max}$, $|J|$ lies between $\phi_0(1-\kappa_{\max}R)$ and
$\phi_0(1+\kappa_{\max}R)$.
\end{proof}

The constant in \cref{eq:true-norm-stability} depends only on the geometry of
the annulus. In particular, it is independent of time, of the resolutions $N$,
$N_\theta$, and $M$, of the mask bandwidth $n_w$, and of how small the mask
values become at the grid points.
We remark that if $U(0)$ contains the values of smooth initial data $u_0$ on
both grids, then $\|\mathcal{L}_2^{1/2}U(0)\|_W^2$ is a quadrature approximation
of $\int_\Omega(\Hinterior+\Ginterior)u_0^2\,\mathrm{d}\mathbf{x}=\|u_0\|_{L^2(\Omega)}^2$.
Hence, for $f=0$,
$\|u_{c,h}(t)\|_{L^2(\Omega)}\le\sqrt{2C_J}\,(1+\delta_h)\|u_0\|_{L^2(\Omega)}$,
where $\delta_h$ is spectrally small. Inhomogeneous boundary data enter the
annular numerical flux linearly and are therefore included in $f$.
\begin{corollary}
\label{cor:convergence}
Suppose $u$ is a smooth exact solution of \cref{eq:original-scalar} with a linear
flux, and let $U_{\mathrm{ex}}(t)$ contain its values on the Fourier and annular
grids. Define the truncation error
$\tau_h=\partial_t U_{\mathrm{ex}}-\mathcal{L}_1\mathcal{L}_2U_{\mathrm{ex}}$.
If $U$ solves \cref{eq:semidiscrete-forced} with $f=0$ and
$U(0)=U_{\mathrm{ex}}(0)$, then
\begin{equation}
  \|u_{c,h}(t)-u(t)\|_{L^2(\Omega)}
  \le\sqrt{2C_J}\int_0^t\|\mathcal{L}_2^{1/2}\tau_h(s)\|_W\,\mathrm{d}s
  +\|\mathcal{R}U_{\mathrm{ex}}(t)-u(t)\|_{L^2(\Omega)} .
  \label{eq:convergence-bound}
\end{equation}
\end{corollary}

Both terms on the right-hand side of \cref{eq:convergence-bound} are
consistency errors. They are spectrally small up to the numerical smoothness of
the masks, so the error grows at most linearly in time. Finally, the values of
$U$ at grid points where the masks (nearly) vanish enter both the semidiscrete
dynamics and $u_{c,h}$ only through $\mathcal{L}_2U$. These values may drift
over time, but they do not affect the reconstructed solution.

\begin{proof}[Proof of \cref{cor:convergence}]
The error $e=U-U_{\mathrm{ex}}$ satisfies
$\partial_t e=\mathcal{L}_1\mathcal{L}_2 e-\tau_h$ with $e(0)=0$. Applying
\cref{thm:true-norm-stability} to $e$ and using the linearity of $\mathcal{R}$
gives
$\|\mathcal{R}e(t)\|_{L^2(\Omega)}\le\sqrt{2C_J}\int_0^t\|\mathcal{L}_2^{1/2}\tau_h(s)\|_W\,\mathrm{d}s$.
The claim follows from the triangle inequality applied to
$u_{c,h}-u=\mathcal{R}e+(\mathcal{R}U_{\mathrm{ex}}-u)$.
\end{proof}

\paragraph{Extension to the sine-Gordon equation}
Let $\Phi_h=[\phi_F,\mathbf{v}_F,\phi_{\mathcal{A}},\mathbf{v}_{\mathcal{A}}]^\top$
as in \cref{subsec:linear-wave}, and let
$\mathcal{L}_2=\diag(\Hinterior,\Hinterior,\Ginterior,\Ginterior)$. Then the
operator \cref{eq:wave-operator} factors as $\mathcal{L}=\mathcal{L}_1\mathcal{L}_2$,
and the semidiscrete sine-Gordon system of \cref{subsec:sine-gordon} reads
\begin{equation*}
  \partial_t\Phi_h=\mathcal{L}_1\mathcal{L}_2\Phi_h+S(u_h),
  \qquad
  S(u_h)=[-\sin(u_F),0,-\sin(u_{\mathcal{A}}),0]^\top,
\end{equation*}
together with $\partial_t u_F=\phi_F$ and $\partial_t u_{\mathcal{A}}=\phi_{\mathcal{A}}$
at every grid point.

\begin{corollary}
\label{cor:sine-gordon-stability}
Suppose the $\phi$-block of $W$ carries the factor $1/c^2$, and define
\begin{align*}
  E_{\mathrm{SG}}(t)
  =\frac{1}{2}\Phi_h^\top W\mathcal{L}_2\Phi_h
  &+\sum_j h^d\,\frac{\Hinterior(\mathbf{x}_j)}{c(\mathbf{x}_j)^2}\big(1-\cos u_F(\mathbf{x}_j)\big)\\
  &+\sum_k \omega_k|J(\mathbf{x}_k)|\,\frac{\Ginterior(\mathbf{x}_k)}{c(\mathbf{x}_k)^2}\big(1-\cos u_{\mathcal{A}}(\mathbf{x}_k)\big),
\end{align*}
where $j$ runs over the Fourier grid and $k$ over the annular grid. Then, for all
$t\ge0$,
\begin{equation*}
  E_{\mathrm{SG}}(t)\le E_{\mathrm{SG}}(0)
  \quad\text{and}\quad
  \|\mathcal{R}\Phi_h(t)\|_{L^2(\Omega)}^2\le4C_J\,E_{\mathrm{SG}}(0),
\end{equation*}
where $\mathcal{R}$ is applied to each field.
\end{corollary}

\begin{proof}[Proof of \cref{cor:sine-gordon-stability}]
The source term contributes
\begin{equation*}
  -\sum_j h^d\,\frac{\Hinterior(\mathbf{x}_j)}{c(\mathbf{x}_j)^2}\,\phi_F(\mathbf{x}_j)\sin u_F(\mathbf{x}_j)
\end{equation*}
and its annular analogue to $\mathrm{d}E_{\mathrm{SG}}/\mathrm{d}t$. Since
$\partial_t u=\phi$ at every grid point, this cancels the time derivative of the
potential terms exactly. The remaining contribution is
$\frac12(\mathcal{L}_2\Phi_h)^\top(W\mathcal{L}_1+\mathcal{L}_1^\top W)(\mathcal{L}_2\Phi_h)\le0$,
so $E_{\mathrm{SG}}(t)\le E_{\mathrm{SG}}(0)$. The potential terms are
nonnegative, so $E_h[\Phi_h(t)]\le E_{\mathrm{SG}}(0)$, and
\cref{lem:reconstruction-bound} gives the bound on $\mathcal{R}\Phi_h$.
\end{proof}
\endgroup

\section{Choice of smooth masks}
    \label{subsec:smooth-masks}

\begin{figure}[htbp]
\centering
\begin{subfigure}[t]{1.0\textwidth}
\centering
\includegraphics[width=\linewidth]{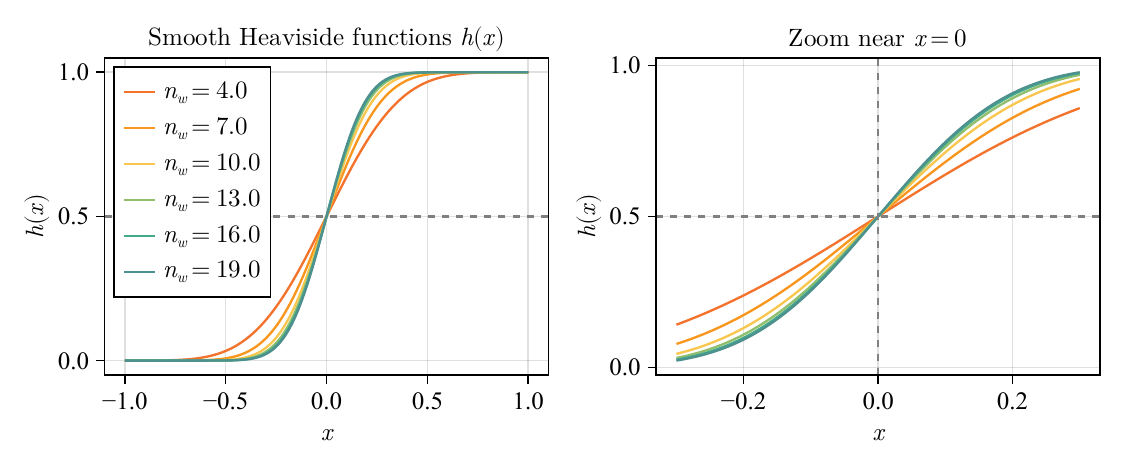}
\caption{One-dimensional smooth Heaviside profiles for several values of $n_w$.}
\label{fig:heaviside}
\end{subfigure}\hfill
\caption{Smooth Heaviside masks used in the apodized formulation with different smooth parameters $n_w$. The multidimensional masks are generated from one-dimensional profiles by translation and dilation in the normal coordinate.}
\end{figure}

This section details the one-dimensional smooth Heaviside profile from which the masks $\Hinterior$, $\Ginterior$, and $\Hexterior$ of \cref{subsec:domain-decomposition} are constructed. The one-dimensional smooth Heaviside profile $h$ satisfies
\begin{enumerate}
    \item $h(x)=0$ for $x\leq 0$;
    \item $h(x)=1$ for $x\geq 1$;
    \item $h\in C^\infty(\mathbb{R})$.
\end{enumerate}
This work uses a family of profiles obtained from antiderivatives of discrete
prolate spheroidal sequences with bandwidth parameter $n_w$
(\cref{fig:heaviside}). The antiderivative is computed using Fourier spectral method on an equispaced grid, and then interpolated to a sufficiently
resolved Chebyshev--Gauss grid on $[0,1]$, and Chebyshev coefficients are then
obtained by a fast Chebyshev transform (note here we do not need the energy property of Legendre spectral method, so a faster Chebyshev spectral method is preferred). Values of $h$ at arbitrary points in
$[0,1]$ are then evaluated by Chebyshev interpolation~\cite{boyd2001chebyshev,trefethen2019approximation}.

The mask bandwidth controls a tradeoff between the initial decay of spectral
coefficients and the eventual roundoff plateau. Smaller
bandwidths give a smoother transition and faster initial decay, but they also
produce a higher high-frequency plateau because high derivatives at the ends of
the transition interval are not exactly zero in floating-point arithmetic. 

\begin{figure}
    \centering
    \includegraphics[width=1\linewidth]{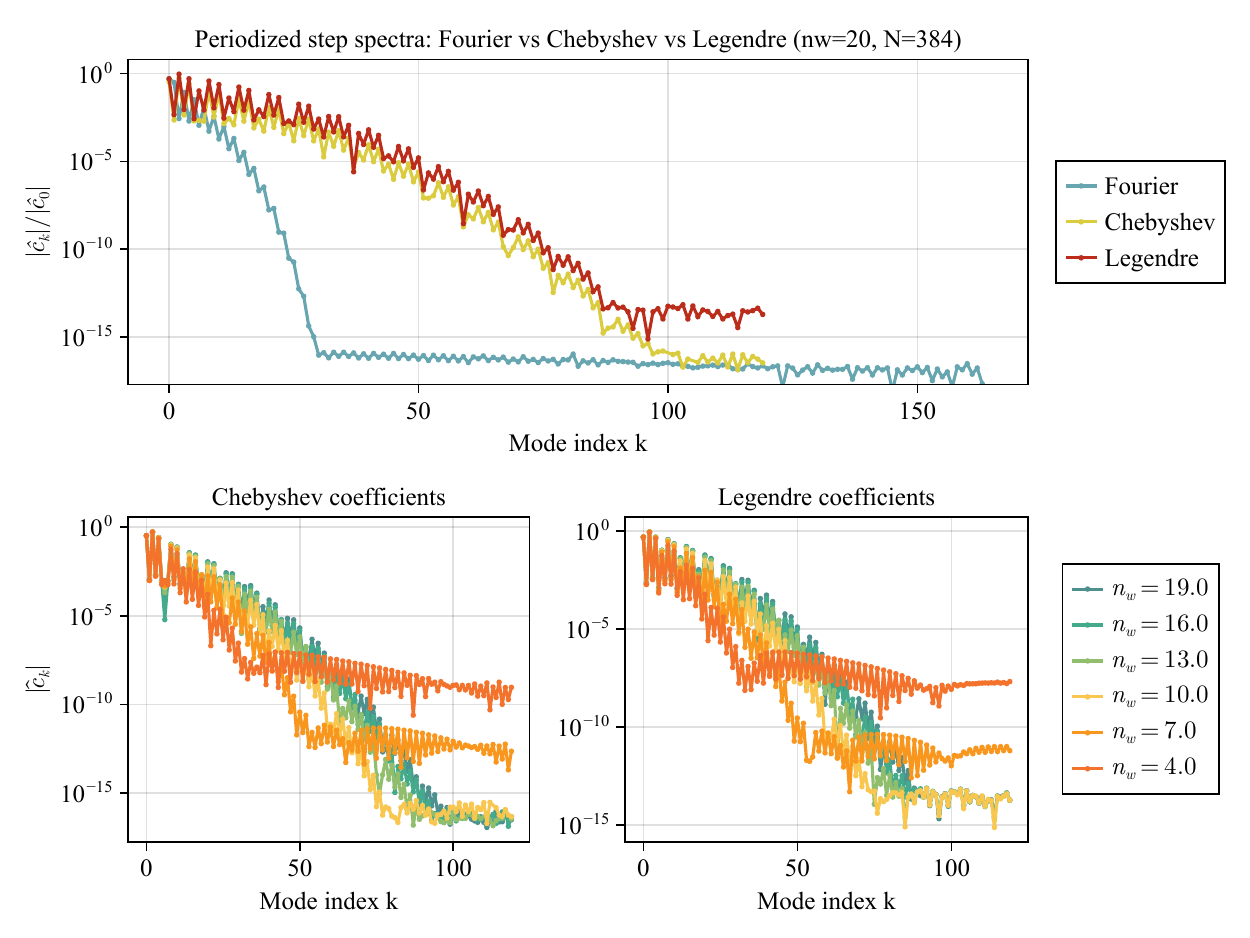}
    \caption{Spectra of the periodized smooth Heaviside profile. The Legendre spectra are used to assess how accurately masked annular data are represented on the radial grid.}
    \label{fig:heav_periodic_spec}
\end{figure}

Since the annular discretization uses Legendre polynomials in the normal
direction, the Legendre spectrum of the periodized mask is also relevant.
\Cref{fig:heav_periodic_spec} compares Fourier, Chebyshev, and Legendre spectra.
The polynomial spectra decay at comparable rates, although the Legendre
coefficients are slightly larger and exhibit a higher roundoff plateau in these
experiments.

\begin{figure}[htbp]
\centering
\begin{subfigure}[t]{0.48\textwidth}
\centering
\includegraphics[width=\linewidth]{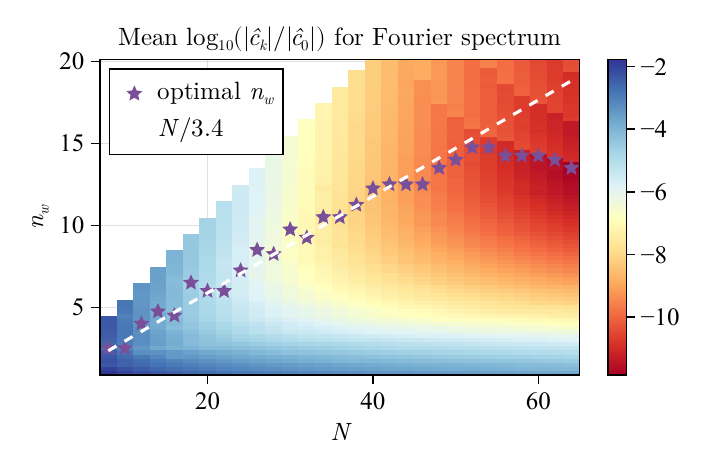}
\caption{Fourier representation.}
\label{fig:Fourop}
\end{subfigure}\hfill
\begin{subfigure}[t]{0.48\textwidth}
\centering
\includegraphics[width=\linewidth]{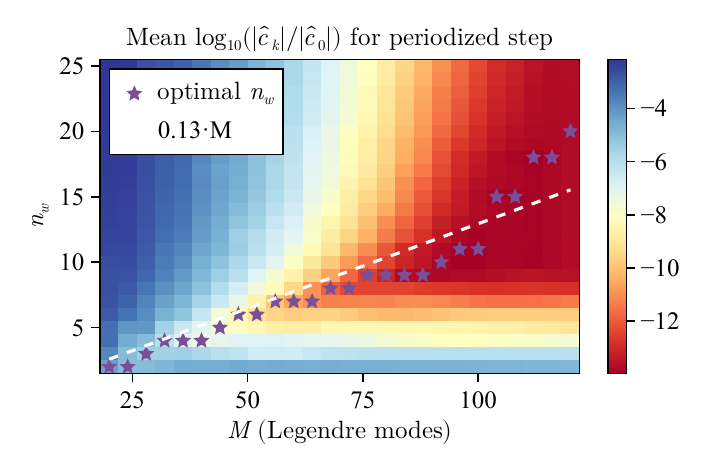}
\caption{Legendre representation.}
\label{fig:Legop}
\end{subfigure}
\caption{Bandwidth dependence of the smooth mask in the Fourier and Legendre representations.}
\label{fig:bandwidth-optimal}
\end{figure}

\Cref{fig:bandwidth-optimal} shows, as a function of resolution and bandwidth $n_w$, the mean magnitude of the normalized spectral coefficients of the mask. The optimal bandwidth grows approximately linearly with resolution, roughly $n_w\approx N/3.4$ in the Fourier representation and $n_w\approx 0.13M$ in the Legendre representation. This dependence motivates the resolution-dependent choice of $n_w$ in the two-dimensional examples of \cref{sec:results}.

\section{Operator discretization error for one-dimensional advection}
\label{sec:sm-adv-op}
\begin{figure}[htbp]
\centering
\includegraphics[width=0.6\linewidth]{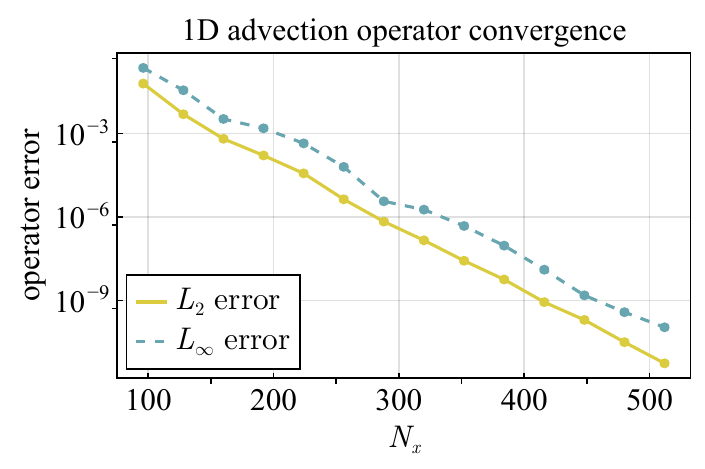}
\caption{Operator discretization error of the 1D advection equation, demonstrating spectral convergence as the spatial resolution increases.}
\label{fig:adv_op_conv}
\end{figure}

\Cref{fig:adv_op_conv} complements the one-dimensional advection test in \cref{subsec:results-1d-advection} by reporting the operator discretization error, which also converges spectrally as the spatial resolution increases.

\section{Variable-coefficient wave equation inside an ellipse}
\label{sec:sm-ellipse}
This section complements the wave-equation tests in \cref{subsec:results-2d-wave} with a smoothly varying wave speed on a simple interior domain. For definitions of diagnostics, refer to  \cref{subsec:diagnostics} of the main text.

In this example, we solve the wave equation inside an ellipse domain 
\[
\Omega = \left\{ (x, y)| \left(\cfrac{x}{1.2}\right)^2 + y^2 \leq 1\right\},
\]
with homogeneous Dirichlet boundary condition. The wave speed is a variable over the space: \begin{equation}
    c^2(x,y) = 1 + 2\,\mathrm{e}^{-3(x^2 + y^2)}, 
\end{equation} so the wave speed peaks at $c(0,0) = \sqrt{3} \approx 1.73$ and falls to $c = 1$ near the boundary.
A Gaussian pressure pulse is initialized at $(-0.75,\,0)$, with the rightward side accelerating through the fast-speed core and re-expanding on the far side, producing visible refraction and asymmetric reflection patterns.

\begin{figure}
    \centering
    \includegraphics[width=0.95\linewidth]{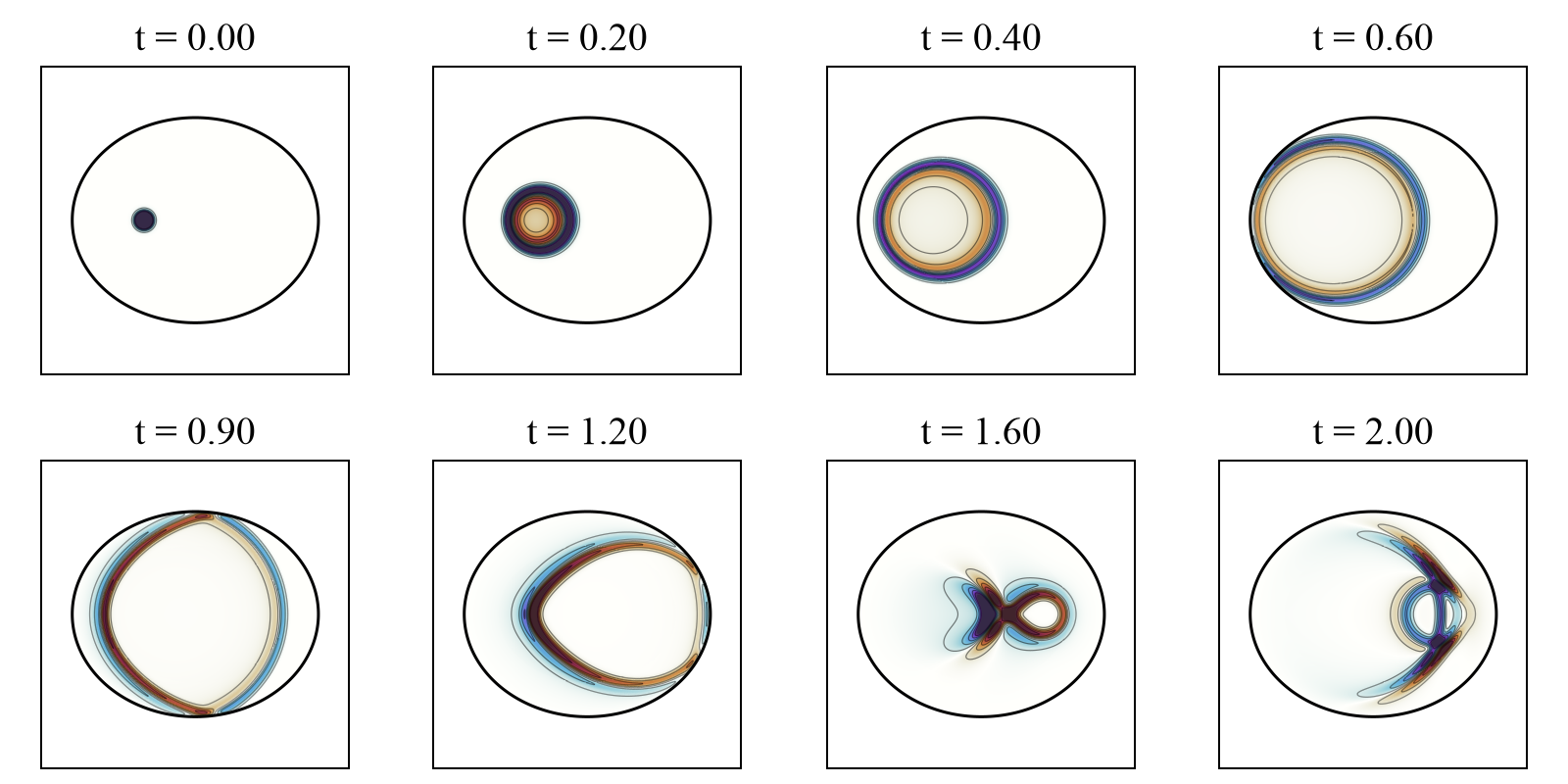}
    \caption{Simulation snapshots of an interior wave problem. The initial condition is a Gaussian pulse. The wave speed is faster at the center of the elliptical domain and slower near the boundary. }
    \label{fig:wavenccsol}
\end{figure}
\begin{figure}
    \centering
    \includegraphics[width=0.95\linewidth]{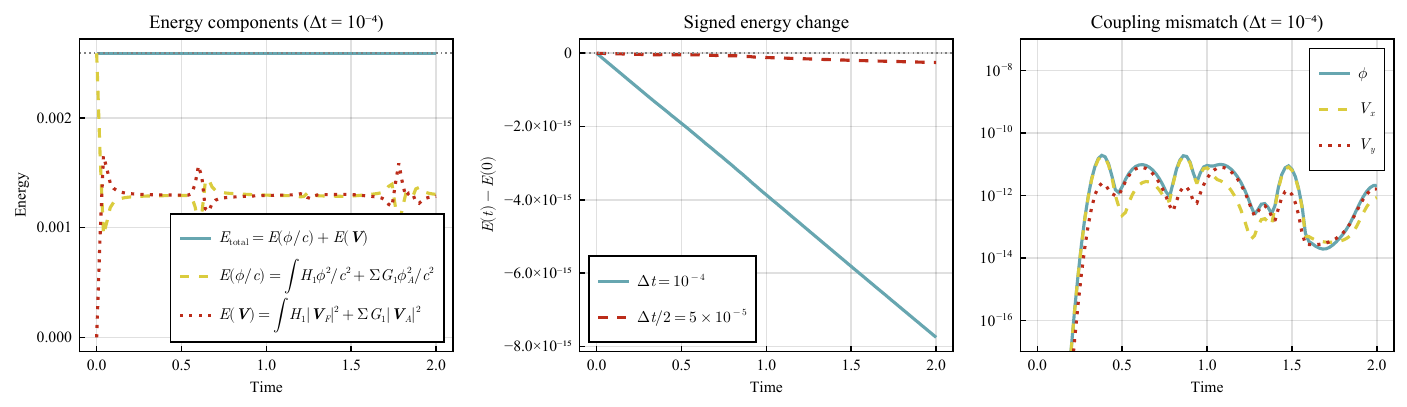}
    \caption{Left: energies $E[\phi/c]$, $E[\mathbf{V}]$, and $E_\mathrm{total}$ over time. Middle: Total energy error $\mathcal{E}_{\text{energy}}$ over time. Right: Magnitude of mismatch between the annular grid and the Cartesian grid.}
    \label{fig:wavenccdiags}
\end{figure}
In Figure \ref{fig:wavenccsol}, we display the solution field $\phi(\mathbf{x}, t)$ at different time $t$. Note that since the wave speed is variable, the Gaussian pulse gradually expands to a non-circular shape until it hits the wall and bounces back.

The entire system should be energy-conserving over time, since a Dirichlet boundary condition is imposed, and there is no energy leakage. 
In Figure \ref{fig:wavenccdiags}, we plot $E[\phi/c](t)$, $E[\mathbf{V}](t)$, and $E_{\mathrm{total}}(t)$ over time (left), as well as the error of $E_{\mathrm{total}}(t)$ (middle). The results demonstrate that the numerical discretization preserves energy up to a small error of order $10^{-14}$. This error numerically scales as $\mathcal{O}(\Delta t^5)$ for a fourth-order Runge--Kutta integrator. Finally, we also compute the mismatch between the annular grid and the Cartesian grid over time in Figure \ref{fig:wavenccdiags} (right). We observe a mismatch error of magnitude $10^{-11}$, consistent with the discretization error of the projection operators.

\section{Cross-validation with a pure Fourier solver}
\label{sec:sm-kink}
In this section, complementing the manufactured-solution test in \cref{subsec:results-2d-sine-gordon}, we solve the sine-Gordon equation on a periodic box of side length $L=2.5$ with a smooth initial condition and compare the results obtained from the apodized spectral method with those from a pure Fourier spectral solver. For the apodized spectral method, we place a fully transparent circular interface of radius $R=0.65$ around the center of the domain, and apply apodization around the interface. We initialize the problem with a smooth kink-antikink configuration. Then we expect the results from the apodized spectral method to match those from the pure Fourier solver, since the solution is smooth and the interface is transparent.

The first-order sine-Gordon state is initialized as $q_0=(u_0,\phi_0,V_{x,0},V_{y,0})$, with $\phi=u_t$ and $V=\nabla u$. Define the smooth periodic squared-radius coordinates
\begin{align}
d_x(x) &= \frac{L}{\pi}\sin\!\left(\frac{\pi(x-x_0)}{L}\right), &
d_y(y) &= \frac{L}{\pi}\sin\!\left(\frac{\pi(y-y_0)}{L}\right),\\
c_x(x) &= \cos\!\left(\frac{\pi(x-x_0)}{L}\right), &
c_y(y) &= \cos\!\left(\frac{\pi(y-y_0)}{L}\right),\\
\rho^2(x,y) &= d_x(x)^2+d_y(y)^2, &
\gamma &= \frac{1}{\sqrt{1-v^2}}.
\end{align}
The kink and antikink layer variables are
\begin{align}
z_1 &= \frac{\gamma\left(\rho^2-R_1^2\right)}{2R_1w}, &
z_2 &= \frac{\gamma\left(\rho^2-R_2^2\right)}{2R_2w},\\
K_1 &= 4\tan^{-1}\!\left(e^{z_1}\right), &
K_2 &= 4\tan^{-1}\!\left(e^{-z_2}\right),\\
K_1' &= \frac{2}{\cosh z_1}, &
K_2' &= -\frac{2}{\cosh z_2}.
\end{align}
The initial displacement and velocity are
\begin{align}
u_0(x,y) &= K_1+K_2-2\pi,\\
z_{1,t} &= -\frac{\gamma v\left(\rho^2+R_1^2\right)}{2R_1^2w}, &
z_{2,t} &= \frac{\gamma v\left(\rho^2+R_2^2\right)}{2R_2^2w},\\
\phi_0(x,y) &= K_1' z_{1,t}+K_2' z_{2,t}.
\end{align}
Finally, because $V=\nabla u$,
\begin{align}
\partial_{\rho^2}u_0
  &= K_1'\frac{\gamma}{2R_1w}+K_2'\frac{\gamma}{2R_2w},\\
V_{x,0}(x,y) &= \left(\partial_{\rho^2}u_0\right)\,2d_x(x)c_x(x),\\
V_{y,0}(x,y) &= \left(\partial_{\rho^2}u_0\right)\,2d_y(y)c_y(y).
\end{align}

\begin{figure}[htbp]
\centering
\begin{subfigure}[t]{0.9\textwidth}
    \centering
    \includegraphics[width=\linewidth]{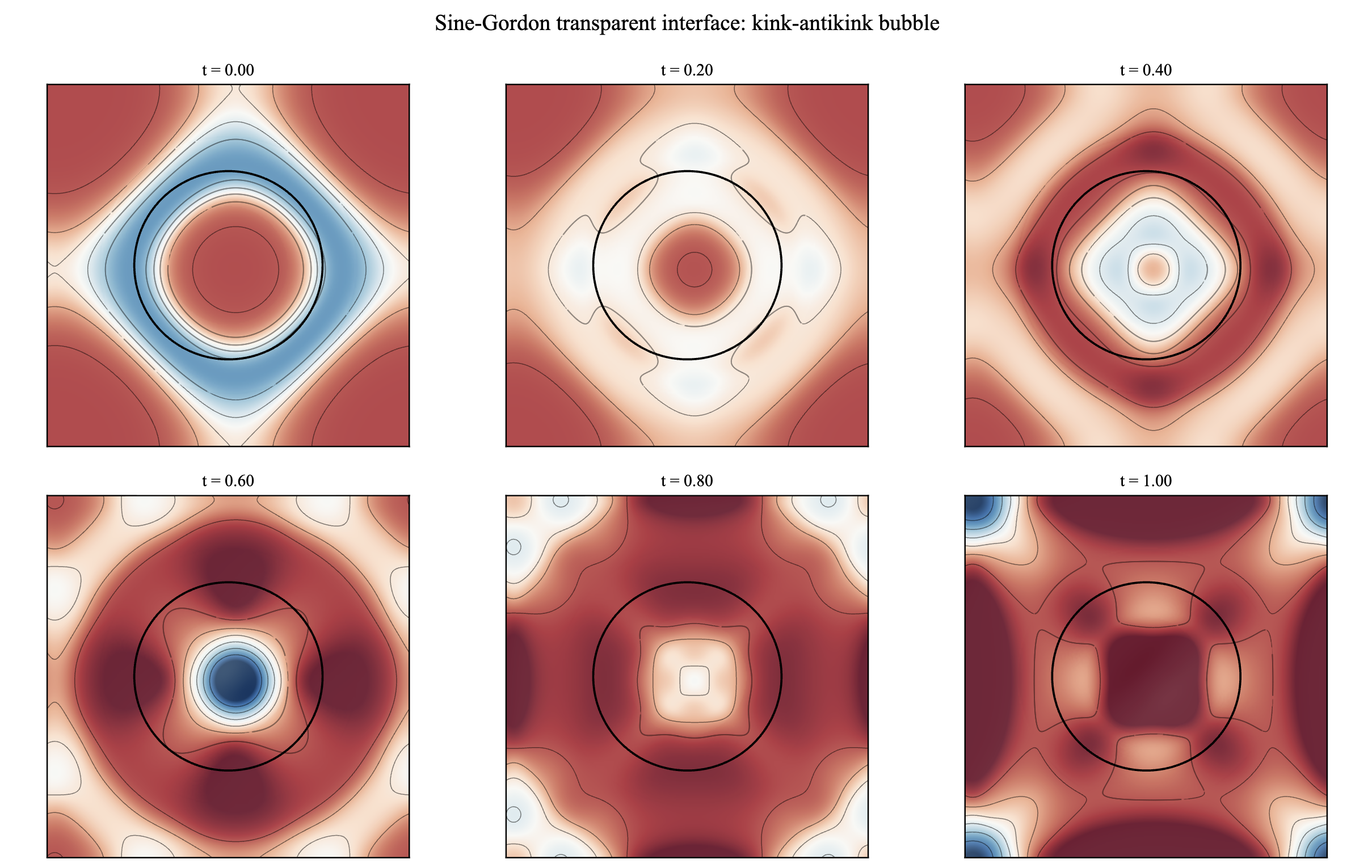}
    \caption{Solution to the kink-antikink bubble test case at $N_x=768$.}
    \label{fig:kink-bubble}
    \end{subfigure}\hfill
    
    \begin{subfigure}[t]{0.6\textwidth}
    \centering
    \includegraphics[width=\linewidth]{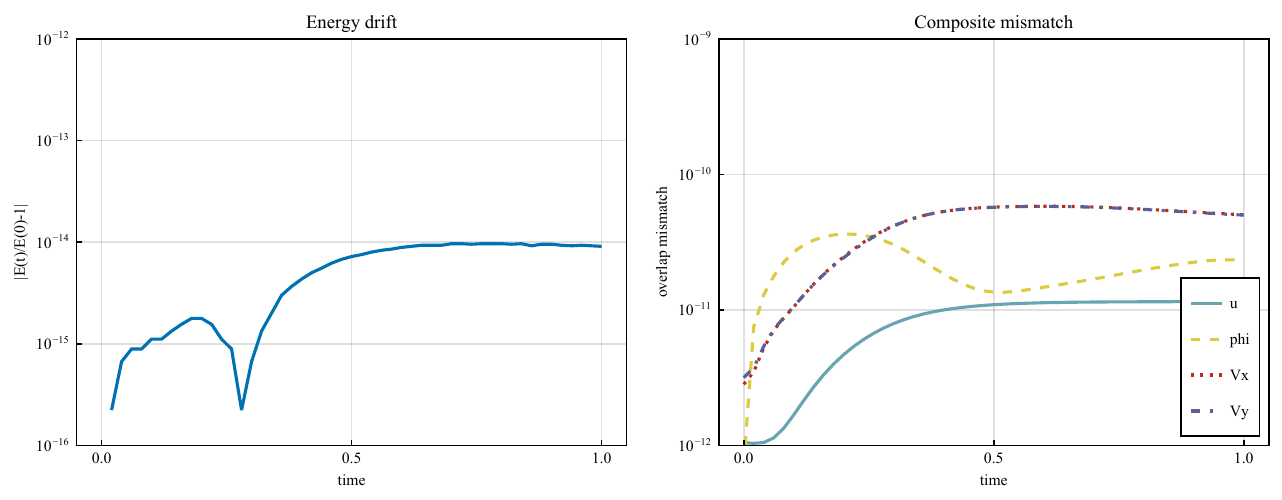}
    \caption{Energy error and field mismatches on the overlapping region.}
    \label{fig:kink-diagnostics}
    \end{subfigure}\hfill
    \begin{subfigure}[t]{0.35\textwidth}
    \centering
    \includegraphics[width=\linewidth]{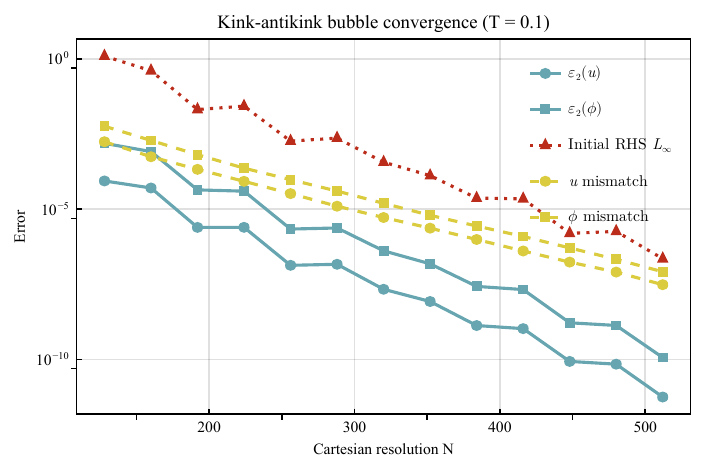}
    \caption{Convergence of the kink-antikink bubble solution.}
    \label{fig:kink-convergence}
    \end{subfigure}\hfill
    \caption{Numerical results for the kink-antikink bubble test case. The top panel shows the solution field $u$ at different time instances. The bottom left panel shows the energy error and the field mismatches in the overlapping region over time. The bottom right panel shows the convergence of the solution as the spatial resolution increases, demonstrating spectral accuracy.}
    \label{fig:kink-results}
\end{figure}

In this test, we choose the parameters $x_0=0.05$, $y_0=-0.03$, $R_1=0.5$, $R_2=0.78$, $w=0.55$, and $v=0.12$. We choose the Cartesian resolution to range from $N_x=128$ to $N_x=512$, and the annular grid is chosen to have an average grid spacing that is $1.8$ times finer than the Cartesian grid. The time step is set to $\Delta t=10^{-4}$, and the simulation is run until $t=0.1$. We compute the $L_2$ norm error between the apodized spectral method and the pure Fourier solver in both the Fourier region $F$ and the annular region $\mathcal{A}$. The results in \cref{fig:kink-results} show that the errors decrease spectrally fast as the resolution increases, confirming that the apodized spectral method accurately captures the dynamics of the sine-Gordon equation in smooth regions without introducing significant errors due to the interface.

\section*{Acknowledgments}
AI tools were used in the preparation of this supplemental material. Specifically, Claude was used for improving the language of the language, as well as deriving the results presented in section~\ref{sec:sm-stability-proofs}. All authors have checked and verified the accuracy of all parts of this work and assume responsibility for all content. The Flatiron Institute is a division of the Simons Foundation.

\end{document}